 \documentclass[preprint,12pt]{elsarticle}
\usepackage{amssymb,amsmath,amsthm,bm,stmaryrd,graphicx,subfigure,float,graphicx,nameref}
\usepackage[colorlinks,pdfborder=001,linkcolor=blue,anchorcolor=blue,citecolor=blue]{hyperref}
\usepackage{epstopdf}
\usepackage{tikz}
\usepackage{color}
\usepackage{lineno}
\usepackage{enumitem}

\newtheorem{thm}{Theorem}
\newtheorem{prop}[thm]{Proposition}
\newtheorem{lem}[thm]{Lemma}

\newtheorem{cor}[thm]{Corollary}
\newtheorem*{main-thm}{Main Theorem}

\theoremstyle{definition}

\theoremstyle{remark}
\newtheorem{rem}{Remark}

\newcommand{\R}{{\mathbb R}}                    
\newcommand{\N}{{\mathbb N}}                    
\newcommand{\I}{{\mathbb I}}                    
\newcommand{\JJ}{{\mathbb J}}                    

\newcommand{\C}{{\mathcal C}}
\newcommand{\Su}{{\mathcal S}}

\newcommand{\cl}{\operatorname{cl}}             
\newcommand{\id}{\operatorname{id}}             

\newcommand{\dist}{\operatorname{dist}}         

\newcommand{\PB}{B(Q)}                         

\date{}

\begin{document}
\begin{frontmatter}

\title{The topological structures of the spaces of associative copulas, Archimedean copulas and strict Archimedean copulas\tnoteref{t1}}
\tnotetext[t1]{The work was supported by National Natural Science Foundation of China (Nos. 12571077,  12401088 and 12471070).}

\author[H. Yang]{Hanbiao Yang}

\address[H. Yang]{Department of Mathematics and Computational Science,
Wuyi University, Jiangmen, Guangdong,  529020, China}
\ead{hongsejulebu@sina.com}

\author[Z. Yang]{Zhongqiang Yang}

\address[Z. Yang]{School of Mathematical Sciences, Center for Applied Mathematics of Guangxi, Guangxi Minzu
University, Nanning, Guangxi, 530006, China}
\ead{zqyang@stu.edu.cn}

\author[D. Liu]{Dongming Liu\corref{mycorrespondingauthor}}
\cortext[mycorrespondingauthor]{Corresponding author.}
\address[D. Liu]{School of Mathematics and Statistics, Center for Applied Mathematics of Guangxi, Yulin Normal University, Yulin, Guangxi, 537000, China}
\ead{dm\_liu@126.com}

\begin{abstract}
Associative and Archimedean copulas are important classes of copulas in dependence modeling.
Using techniques from infinite-dimensional topology, we investigate the topological
structures of the spaces of associative, Archimedean, and strict Archimedean copulas.
Let $Q=[-1,1]^{\N}$ be the Hilbert cube and let $s=]-1,1[^{\N}$ be its pseudo-interior.
Denote by ${\mathcal C}_e$, ${\mathcal C}_a$, ${\mathcal C}_A$, and ${\mathcal C}_{sA}$ the spaces of exchangeable, associative,
Archimedean, and strict Archimedean copulas, respectively.
We prove the main result in this paper: \(({\mathcal C}_e,{\mathcal C}_a,{\mathcal C}_A,{\mathcal C}_{sA})\) is homeomorphic to 
\[
(\I \times Q\times Q, \{0\}\times Q\times Q, \{0\}\times Q\times s, \{0\}\times s\times s)
\]
 which gives a positive answer to a problem in a paper written by Liu and Yang in 2023. 
 \end{abstract}

\end{frontmatter}

\section{Introduction and main result}

Copulas form the cornerstone of multivariate dependence modeling. Sklar's theorem (see \cite{Sklar-1959}) decouples their dependence structure from marginal distributions, making them widely used in probability, statistics, actuarial science, and environmental risk assessment.   Within the landscape of copula subclasses, associative copulas ($\C_a$) and Archimedean copulas ($\C_A$), including  strict Archimedean copulas ($\C_{sA}$), are of particular significance. Associative copulas generalize flexible dependence patterns via their defining associativity property, while Archimedean copulas offer tractable parametric representations  that have made them workhorses in practical applications (\cite{Jaworski-Durante-2010,Genest-2007,Genest-Rivest-1993,McNeil-Neslehova-2009}).
Topological analysis of copula spaces is not only of great significance in theoretical research but also directly enables rigorous investigation of core statistical challenges in dependence modeling, specifically copula approximation (see \cite{Mnatsakanov-Albrecher-2022,Tsionas-Andrikopoulos-2020,Zhou-Xie-2022}) and the continuity of dependence measures (such as Kendall's tau and Spearman's rho, see \cite[Chapter 5]{Nelsen-2006}), both of which are essential foundations for valid inference on dependent random variables.

Early research on the topological theory of copulas predominantly centered on investigating the topological properties of general copula spaces.  For
example,  the copula space $\C$  is compact and convex in the topological vector space $C(\I^2,\R)$, the set of all continuous maps from $\I^2=[0,1]^2$ to the real numbers set $\R$, endowed with the uniform metric $\|\cdot\|$, and the set of all exchangeable copulas  $\C_{e}$ is  compact and convex in $(\C,\|\cdot\|)$ (see \cite{Klement-Mesiar-2001,Klement-Mesiar-2004,Schweizer-1991}). It has been proved  that every  associative copula is exchangeable, and  the set $\C_a$ is compact in $C(\I^2,\R)$ (see \cite{Durante-Sempi-2015,Schweizer-1991,Klement-Mesiar-2000}).  In 2001, Klement et al. \cite{Klement-Mesiar-2001} established a critical
density result:   the classes of strict and non-strict
Archimedean copulas are two dense subsets of $(\C_{a},\|\cdot\|)$.  Later, in 2016, Durante et al.  \cite{Durante-Fernandez-Sanchez-2016} showed that $\C_a$ is a nowhere dense set in $(\C_{e},\|\cdot\|)$, thereby providing an affirmative answer to the paper \cite[Problem 10]{Alsina-Frank-2003}.

Recent advances have extended this analytical framework to deeper explorations of the topological structures of $\C$ and its subfamilies.  Notably, in 2023,  the authors of \cite{Liu-Yang-2023} leveraged tools from infinite-dimensional topology to prove that   both $(\C,\|\cdot\|)$ and  $(\C_{e},\|\cdot\|)$ are homeomorphic to   the Hilbert cube $Q$;  as a direct consequence, these spaces all possess the fixed-point property. Very recently, Fern$\acute{\rm a}$ndez-S$\acute{\rm a}$nchez and Trutschnig \cite{Fernandez-Sanchez-Trutschnig-2026} proved that the space $\mathcal{C}$ endowed with the metric $D_1$ is homeomorphic to the separable Hilbert space $\ell^2$. Moreover, in \cite{Durante-Fernandez-Sanchez-Trutschnig-2026},  Durante et al. study some subfamilies of (quasi-)copulas and prove that several are homeomorphic to the Hilbert cube $Q$. The proof of the main theorem in
 \cite{Liu-Yang-2023} explicitly relied on the convexity of $\C$  and $\C_e$. 
However,   the set  $\C_{a}$ is well known to lack convexity. For further research,   a more difficult but more meaningful open problem was posed in \cite{Liu-Yang-2023} and \cite[Chapter 5]{Yang-book-2025}: Is the topological space  $(\C_{a},\|\cdot\|)$ also homeomorphic to  the Hilbert cube $Q$ ?
Using the main theorem in the current paper, we provide an  affirmative answer to this question.

The purpose of the present paper is to study the topological structures of associative copulas, Archimedean copulas and strict Archimedean copulas.  Let $\JJ=[-1,1]$ and $Q = \JJ^\N $ (the classical Hilbert cube) with pseudo-interior $s = ]-1,1[^{\mathbb{N}}$. As the main result in the present paper, we shall prove the following theorem:

\begin{main-thm}\label{main-thm-3}
The following quadruple homeomorphism holds:
\[
(\C_e,\C_a,\C_A,\C_{sA})\approx([0,1]\times Q\times Q, \{0\}\times Q\times Q,\{0\}\times Q\times s,\{0\}\times s\times s).
\]
\end{main-thm}

\begin{rem}
Based on the Main Theorem, we deduce that $\mathcal{C}_{a}\approx Q$ and Corollary \ref{cor-qute-homeo}, which gives a positive answer to \cite[Problem 1]{Liu-Yang-2023}.
\end{rem}

\begin{rem}
It is well-known that $s\approx\prod_{n=1}^{\infty}\R\approx\ell^2$ (The Anderson Theorem, see \cite{Anderson-1966}). Applying the Main Theorem, we can obtain that both spaces of Archimedean copulas and of strict Archimedean copulas  are homeomorphic to the separable Hilbert space $\ell^2$.
\end{rem}

The paper is structured as follows: Section \ref{Preliminaries} reviews preliminary definitions and results. Section \ref{Archimedean-copulas} discusses the topology  on the set of Archimedean copulas  most of which are well known. Sections \ref{topology-ass-copula} and \ref{topology-Ar-copula}
prove the Theorems \ref{main-thm-1} and \ref{main-thm-2}, respectively, which give the topological structures of the pairs $(\C_e,\C_a)$, $(\C_a,\C_A)$ and $(\C_a,\C_{sA})$. Section \ref{topology-non-strict-ar-copula} establishes an example which shows that a sequence of non-strict Archimedean copulas can converge to an element of $\C_a\setminus \C_A$. the $Z_\sigma$-space property for non-strict Archimedean copulas and gives explicit examples. in Section \ref{sec:triple-layers}, the topological structure of the finite-generator layers is given, and in Section \ref{sec:triple-relative}, using the result in last section, we give a cap set in $\C_a$. Section \ref{sec:triple-transfer} obtains the last result to prove the Main Theorem: Strong universality in the relative absorbing system, and Section \ref{sec:triple-final} prove the Main Theorem.

\section{Preliminaries}\label{Preliminaries}

Throughout the whole paper, $\R^n$ is the $n$-dimensional Euclidean space, $\|\cdot\|$ denotes the usual Euclidean norm in $\R^n$, $\I=[0,1]$ is the unit closed interval and $\N=\{1,2,\cdots\}$ is the set of all natural numbers. To distinguish ordered pairs, we use the following notation to denote intervals:
\begin{gather*}
 [a,b]=\{x\in\R\mid a\leq x\leq b\}, ~~[a,b[=\{x\in\R\mid a\leq x<b\},\\
 ]a,b]=\{x\in\R\mid a< x\leq b\}, ~~]a,b[=\{x\in\R\mid a< x<b\}.
 \end{gather*}
 For  topological spaces $X$ and $Y$, $X\approx Y$ means that $X$ and $Y$ are homeomorphic. And for their subspaces $A$ and $B$, respectively, if there exists a homeomorphism $h:X\to Y$ such that $h(A)=B$, then  the pairs $(X,A)$ and $(Y,B)$ are called {\bf pairwise homeomorphic} and are denoted by $(X,A)\approx (Y,B)$. Similarly, for triple and quaternary, etc.

For a topological space $X$, let $C(X,\R)$ and $C^B(X,\R)$ be the vector spaces of all continuous maps and of all continuous bounded maps from $X$ to $\R$,
respectively, with the standard linear structure. Then $(C(X,\R),\mathcal{T}_p)$ and $(C^B(X,\R),\mathcal{T}_p)$ are linear spaces, where $\mathcal{T}_p$ is the pointwise converging topology. And $(C^B(X,\R),\|\cdot\|)$ is a Banach space, where for $f\in C^B(X,\R)$,
\[\|f\|=\sup\{|f(x)|\mid x\in X\}.\]

Let $\mathbb{J}=[-1,1]$ and $Q=\mathbb{J}^\N$ be the product space of countable $\JJ $'s, which is called the {\bf Hilbert cube}. The two subspaces $s=]-1,1[^\N$ and $B(Q)=Q\setminus s$ of $Q$ are called
the {\bf pseudo-interior of the Hilbert cube} and {\bf pseudo-boundary of the Hilbert cube}, respectively.

\subsection{Copulas, associative copulas and Archimedean copulas}\label{pre-copula}

A {\bf  bivariate  copula} (briefly, {\bf  copula}) is a map $C:\I^2\to \I$ satisfying the following conditions:
\begin{enumerate}
\item[(i)] $C$ is {\bf grounded}, i.e., $C(x,0)=0=C(0,y)$ for all $x,y\in \I$;
\item[(ii)] $C$ has {\bf uniform margins}, i.e., $C(x,1)=x$ and $C(1,y)=y$ for all $x,y\in \I$, and
\item[(iii)] $C$ is {\bf 2-increasing}, i.e.,   for all $x_1,x_2\in \I$ and $y_1,y_2\in \I$ with $x_1\leq x_2$ and $y_1\leq y_2$, then
$$C(x_2,y_2)-C(x_2,y_1)-C(x_1,y_2)+C(x_1,y_1)\ge 0.$$  
\end{enumerate}
  Denote the set of all copulas by $\C$. For example, the functions
$M, W, \Pi:\I^2\to\I$ which are defined by
\begin{gather*}
M(u,v)=\min\{u,v\},\\
W(u,v)=\max\{u+v-1,0\},\\
\Pi(u,v)=uv,
\end{gather*}
respectively, are three important copulas. And
\[W(u,v)\le C(u,v)\le M(u,v)\]
for each copula $C$ and $(u,v)\in \I^2$, see \cite{Frechet-1951}, cf. e.g., \cite{Yang-book-2025}.
The copulas $M$ and $W$ also are important for the present paper.
The following property of copulas is fundamental.

\begin{lem}{\rm \cite[Theorem 2.2.4]{Nelsen-2006}}\label{Lipschitz-condition-1}
Let $C$ be a copula. For $(x_1,y_1), (x_2,y_2)\in\I^2$, then
\begin{equation}\label{1-Lipschitz-condition-1}
|C(x_2,y_2)-C(x_1,y_1)|\leq|x_2-x_1|+|y_2-y_1|.
\end{equation}
Hence, $C$ is uniformly continuous.
\end{lem}

Moreover, as a subspace of $(C^B(\I^2,\R),\|\cdot\|)=(C(\I^2,\R),\|\cdot\|)$, the set $\C$ is a compact and convex set, see \cite{Durante-Sempi-2015}.
 \textbf{We always assume the set $\C$ and its subsets with the  metric induced by $\|\cdot\|$.}  For other metrics and  properties on $\C$, see \cite{BERGHAUS-Bucher-2017,Bucher-Vetter-2017,Darsow-Olsen-1995,Fernandez-Trutschnig-2015,Trutschnig-2011}. The following lemma  is a corollary of Lemma
 \ref{Lipschitz-condition-1} and we will use it repeatedly in what follows without further citation:

\begin{lem}{\rm\cite[Theorem 1.7.6]{Durante-Fernandez-Sanchez-2016}}\label{lem-pointwise-uniformly-eq}
Let $C_{n}\ (n\in\N)$ and $C_{0}$ be in $\C$. If the sequence $(C_{n})_{n\in\N}$ converges to $C_{0}$ pointwise as $n$ goes to $\infty$, then $(C_{n})$ converges to $C_{0}$ uniformly as $n\to\infty$, that is, $\|C_n-C_0\|\to 0$ as $n\to\infty$.
\end{lem}

A copula $C\in\C$ is called {\bf  exchangeable}  if $C(x,y) = C(y,x)$ for all $x,y$ in $\I$, and $C$ is said to be {\bf  associative} if
$C(C(x,y),z)=C(x,C(y,z))$ for all $x,y,z\in\I$.
The set of all exchangeable (resp. associative) copulas is denoted by $\C_{e}$ (resp. $\C_{a}$). It is well-known that a copula is associative if and only if it is a triangular norm  and, conversely, a triangular norm is a copula if and only if it satisfies 1-Lipschitz-condition (i.e. Formula (\ref{1-Lipschitz-condition-1}) in Lemma \ref{Lipschitz-condition-1}).  The fact that $\C_{a}\subset  \C_{e}$
first was proved by H\"{o}lder \cite{Holder-1901} in 1901 and, in \cite[Theorem 2.43]{Klement-Mesiar-2000}, a new proof of it was given.
 The sets $\C_{a}$ and $\C_{e}$ are closed (hence compact) in $\C$. And
   $\C_{e}$ is convex in $(C(\I^2,\R),\|\cdot\|)$ but  $\C_{a}$ is not (see \cite{Klement-Mesiar-2001,Klement-Mesiar-2004}). For more information on exchangeable and associative copulas, refers to \cite{Alsina-Frank-2006,Durante-Klement-Saminger-2022,Ghiselli-2013,Schweizer-Sklar-1983}.

Let
\begin{gather*}
\begin{array}{ll}\Phi= \big\{\hspace*{-3mm}& \phi: \I \to [0,+\infty]\mid \phi  \mbox{ is  continuous, convex} \\
&\mbox{and strictly decreasing, and }  \phi (1)=0,\phi (\tfrac{1}{2})=1\big\};\\
\end{array}
\end{gather*}
\[\hspace*{-45mm}\Phi_s=\big\{\phi \in\Phi \mid \phi (0)=+\infty\big\}.\]
Then $\Phi _s\subset \Phi $.
We can think that $\Phi$ is a set in the vector space $C(]0,1],\R)$.
 Then, $\Phi$, $\Phi_s $ and $\Phi\setminus\Phi _s$ are convex in $C(]0,1],\R)$.

For each $\phi \in\Phi $, $\phi$ is a homeomorphism from $\I $ to $[0,\phi(0)]$. Hence, we can define the inverse map $\phi^{-1}: [0,\phi(0)]\to \I $.
Moreover, we can naturally extend it to $[0,+\infty]$ by defining  $\phi ^{-1}(x)=0$ for $x\in [\phi(0),+\infty]$.

Let
\[
\Psi=\big\{\phi ^{-1}\mid \phi\in\Phi\big\},\qquad \Psi_s=\big\{\phi ^{-1}\mid \phi\in\Phi_s\big\}.
\]
Then
\begin{gather*}
\begin{array}{ll}\Psi= \big\{\hspace*{-3mm}& \psi: [0,+\infty]\to \I \mid \psi \mbox{ is  continuous, convex} \\
&\mbox{and strictly decreasing on } [0,m_\psi], \\
&\mbox{and } \psi(0)=1, \psi(+\infty)=0,\psi(1)=\tfrac{1}{2}\big\},\\
\end{array}
\end{gather*}
where,
\[m_\psi=\inf\{x\in [0,+\infty]\mid \psi(x)=0\}\ge 2.\]
And
\[\hspace*{-27mm}\Psi_s=\big\{\psi\in\Psi\mid \psi(x)>0 \mbox{ for each }x\in [0,+\infty[~\big\}.\]
Note that a nonnegative convex function on $[0,+\infty[$ with limit $0$ at $+\infty$ is nonincreasing.
Moreover, it must be strictly decreasing as long as it is positive: if
$\psi(s)=\psi(t)>0$ for some $0\le s<t$, convexity and monotonicity would force
$\psi$ to be constant on $[s,+\infty[$, a contradiction.
Consequently, the strict monotonicity condition in the description of $\Psi$
follows from convexity, nonnegativity and the prescribed limit.
These conditions, together with the normalization conditions (that is, $\psi(1)=\tfrac{1}{2}$), are preserved
under uniform convergence. Thus $\Psi$ is closed in the Banach space
$(C([0,+\infty],\R),\|\cdot\|)$.

And $\phi\mapsto \phi^{-1}$ defines a bijection from $\Phi$ onto $\Psi$ and from $\Phi_s$ onto $\Psi_s$. Moreover, as with $\Phi$,
the sets $\Psi$, $\Psi_s $ and $\Psi\setminus\Psi _s$ are convex in the vector space $C([0,+\infty],\R)$.

Using them, we can
define
a copula $C_\phi :\I^2\to \I$ as follows:
$$C_\phi (u,v)=\phi ^{-1}(\phi (u)+\phi (v)).$$
The copula $C_\phi $ is called an {\bf  Archimedean copula} generated by $\phi $, and the map $\phi $ is called a {\bf  generator} of $C_\phi $.
 In most literature, the condition that $\phi (\tfrac{1}{2})=1$ is not required.  However, in \cite{Durante-Fernandez-Sanchez-2016}, the authors required the condition. This does not cause us any problems, on the contrary, the benefit is that it makes the map $\phi \mapsto C_\phi $ an injection. See Theorem \ref{injection}, which was claimed in \cite{Durante-Fernandez-Sanchez-2016} without proof.

The copula $C_\phi $ is called a {\bf strict Archimedean copula} if $\phi \in\Phi _s$,  and $C_\phi $ is called a {\bf non-strict Archimedean copula} if $\phi \in\Phi \setminus\Phi _s$. Let  $\mathcal{C}_A$ (resp. $\mathcal{C}_{sA}$) be the set of all
Archimedean copulas (resp. strict Archimedean copulas). It is not hard to verify that each Archimedean copula
is associative. Hence,
\[\C_{sA}\subset\C_A\subset \C_{a}.\]

For $C\in\C$, define 
\begin{gather*}
\Delta_C=\{u\in\I\mid C(u,u)=u\}.
\end{gather*}
Then $\Delta_C$ is a closed set in $\I$ and $0,1\in \Delta_C$. Elements in $\Delta_C$ are called {\bf idempotents} of $C$.

\begin{thm}\label{non-Ar}\rm{ (\cite{Ling-1965}, cf. \cite{Sanchez-Quesada-Molina})} An associative copula $C$ is an  Archimedean copula if and only if $\Delta_C=\{0,1\}$.
Therefore, $W,\Pi\in\C_A$ but $M\not\in\C_A$.
\end{thm}

For a  family of $\mathcal{A}=\{C_i\,\mid  i\in\N ~\mbox{and }i<n\}$ , where $n\leq \infty$, of
copulas, and a family of $\mathcal{I}=\{]a_i,b_i[\,\mid i\in\N ~\mbox{and }i<n\}$ of pairwise disjoint non-empty open intervals in $\I$, we can define the {\bf ordinal sum} of $\mathcal{A}$ and $\mathcal{I}$ as follows

$$
C(\mathcal{A},\mathcal{I})(u,v)=\left\{
\begin{array}{ll}
a_i+(b_i-a_i) C_i(\frac{u-a_i}{b_i-a_i},\frac{v-a_i}{b_i-a_i}) & (u,v)\in [a_i,b_i]^2,\\
\min\{u,v\} & {\rm otherwise.}
\end{array}
\right.
$$
Note that when $n=1$, $\mathcal{A}=\mathcal{I}=\emptyset$ 
and $
C(\mathcal{A},\mathcal{I})(u,v)=M(u,v).$
\begin{thm}\label{thm-ordinal-sum}\rm{(\cite{Ling-1965}, cf. \cite{Sanchez-Quesada-Molina})} A copula $C$ is associative if and only if it is an ordinal sum of a collection
of a family $\mathcal{A}$ of Archimedean copulas and a family $\mathcal{I}$ of pairwise disjoint non-empty open intervals in $\I$. Then, $\mathcal{I}$ consists of the complementary intervals of $\Delta_C $ in $\I$.
Therefore, $
C(\mathcal{A},\mathcal{I})\in\C_A$ if and only if $\mathcal{A}=\{C_1\}$ for some $C_1\in\C_A$ and $\mathcal{I}=\{]0,1[\}$.
\end{thm}

\subsection{A(N)Rs, homotopy dense and $Z$-sets}

For convenience, all the spaces considered in this subsection and the next subsection are separable
and metrizable.

For a  space $X$, a set $A$ is called a {\bf retract} of $X$ if there exists a continuous map $r:X\to A$ such that
$r|_A=\id_A$. Then, $r$ is called a {\bf retraction} from $X$ onto $A$. Trivially, every retract of $X$ is closed in $X$. A  space $X$ is called an {\bf absolute (neighborhood) retract} (in short, {\bf A(N)R}) if for each  space $Y$ which contains $X$ as a closed subspace, $X$ is a retract of $Y$ (of a neighborhood of $X$ in $Y$).
A set $D$ in $X$ is called {\bf homotopy dense} if there exists a homotopy $H:X\times\I\to X$ such that $H_0=\id_X$ and $H(X\times ]0,1])\subset D$.
If  $D$ is  homotopy dense in $X$, then there exists a homotopy $H:X\times\I\to X$ such that $H_0=\id_X$, $H(X\times ]0,1])\subset D$ and $d(H(x,t),x)\leq t$ for every $(x,t)\in X\times \I$. See \cite[Proposition 1.5.1]{Yang-book-2025}.
A metric space $(X,d)$ is said to have \textbf{(cse)-property} if there exists a constant  $L>1$ such that   for every locally finite and countable simplicial complex $K$ and every map $f: K^{(0)}\rightarrow X$ from the $0$-skeleton   $K^{(0)}$ of  $K$ to $X$, there exists a continuous extension $\overline{f}:|K|\rightarrow X$ such that, for every simplex $\sigma\in K$
\[ \operatorname{diam}(\overline{f}(\sigma))\leq L\operatorname{diam}f(\sigma^{(0)}),\]
where $\operatorname{diam} A$ is the diameter of a set $A$ in the metric space $(X,d)$, and $\overline{f}:|K|=\bigcup_{\sigma\in K}\sigma\rightarrow X$
is continuous if and only if $\overline{f}|_\sigma:\sigma\rightarrow X$
is continuous for each $\sigma\in K$.

\begin{thm}\rm{(\cite{Sakai-2000}, cf. \cite[Theorems 1.3.13 and 1.5.5]{Yang-book-2025} )}
\label{AR-h-dense}Let $(X,d)$ be a separable metric space and $D$ a dense set in $X$. If the metric space $(D,d)$ has the (cse)-property, then $X$ and $D$ are ARs, and $D$ is homotopy dense in $X$.
\end{thm}

A closed set $A$ in a metric space $(X,d)$ is called a {\bf $Z$-set} in $X$ if for each continuous map $\varepsilon:X\to ]0,1[$, there exists
a continuous map $f:X\to X\setminus A$ such that $d(f(x),x)<\varepsilon(x)$. Trivially, each $Z$-set is a nowhere dense closed set in $X$, however, the converse is not true, for example, a set $A$ in $\I$ is a $Z$-set if and only if $A\subset \{0,1\}.$ If $(X,d)$ is compact, we only need to consider  constant maps $\varepsilon:X\to ]0,1[$. We use $\mathcal{Z}(X)$ to denote the family of $Z$-sets in $X$. Then $\mathcal{Z}(X)$ is closed with respect to finite unions. Obviously, if a closed set $A$ in $X$ is disjoint from a homotopy dense set, then $A$ is a $Z$-set in $X$. A {\bf $Z$-embedding} means an embedding whose image is a
$Z$-set.

\begin{thm}\rm{(\cite{Liu-2024})}\label{Z-set} The set $\mathcal{C}_a$ is a $Z$-set in $\mathcal{C}_e$.
\end{thm}

A set $A$ in a space $X$ is called a {\bf $Z_\sigma$-set} if it is a countable union of $Z$-sets in $X$. Let $\mathcal{Z}_\sigma(X)$ be the family of all $Z_\sigma$-sets. For example, $B(Q)\in \mathcal{Z}_\sigma(Q)$. Note that every closed $Z_\sigma$-set is also a $Z$-set in a topologically complete space, see \cite[Lemma 6.2.2]{vanMill-book-1989} or \cite[Theorem 1.4.2]{Yang-book-2025}. 

A metric space $(X,d)$ is said to have {\bf disjoint-cells property} if for each $ \varepsilon>0$, for each $n\in\N$ and for each continuous map $f:\I^n\times\{0,1\}\to X$, there exists a continuous map $g:\I^n\times\{0,1\}\to X$ such that $d(f,g)<\varepsilon$ and $g(\I^n\times\{0\})\cap g(\I^n\times\{1\})=\emptyset.$

\begin{thm}\rm{(Toru\'{n}czyk
Characterization Theorem for the Hilbert Cube, \cite{Torunczyk-Manifolds}, cf. \cite[Theorem 1.7.1]{Yang-book-2025})} \label{char-Hibert-cube} A metrizable space $X$ is homeomorphic to the
Hilbert cube $Q$ if and only if it is a compact AR with the
 disjoint-cells property.
 \end{thm}

 Moreover, we have the following theorem:
 \begin{thm}\rm{($Z$-set Unknotting Theorem in the Hilbert Cube, \cite{Henderson-1970}, cf. \cite[Theorem 1.4.8]{Yang-book-2025})}\label{Z-set unknotting}  Every homeomorphism between two $Z$-sets in $Q$ extends to a homeomorphism of $Q$. Moreover, let $d$ be an admissible metric on $Q$. Then for each $\varepsilon>0$, there exists $\delta>0$ such that for each pair  $A,B$ of $Z$-sets in $Q$, if there exists a homeomorphism $h:A\to B$ which satisfies $d(h,\id_Q)<\delta$,  then there exists a homeomorphism $\overline{h}:Q\to Q$ such that $\overline{h}|_A=h$ and $d(\overline{h},\id_Q)<\varepsilon$.
  \end{thm}


\subsection{Strong universality and absorbing sets}
\label{subsec:relative-absorbing-preliminaries}

We need some results concerning absorbing sets and their relative
universality. We restrict our discussion to what is needed in the present paper. For a general treatment of these concepts and their properties, see \cite{BGM, Banakh-Radual-1996,DVM,vanMill-book-1989,Sakai-book-2020,Yang-book-2025}. 

Let $(Y,d)$ be an ANR, and let $A\subset Y$. We say that $A$ is
{\bf strongly $\mathcal{F}_\sigma$-universal in $Y$} if, for every compact
metric space $K$, every closed subset $L\subset K$, every
$\mathcal{F}_\sigma$-set $U\subset K$, every continuous map $\varepsilon:Y\to (0,+\infty)$, and every continuous map $f:K\to Y$
such that $f|_L$ is a $Z$-embedding, there exists a $Z$-embedding
$g:K\to Y$  such that
\[
g|_L=f|_L,\qquad d(g(x),f(x))<\varepsilon(f(x)),\qquad g^{-1}(A)\setminus L=U\setminus L.
\]
 If the same condition is required only for compact sets
$U\subset K$, then $A$ is said to be {\bf strongly $\mathcal{M}_0$-universal  in $Y$}.
An {\bf $\mathcal{F}_\sigma$-absorber} of $Y$ is a $Z_\sigma$-set
which is strongly $\mathcal{F}_\sigma$-universal in $Y$. It is straightforward to verify that if $A$ is an  $\mathcal{F}_\sigma$-absorber of $Y$ and $B=\bigcup_{n\in\N}B_n$, where
$B_n$ are compact $Z$-sets in $Y$, then $A\cup B$ is also an  $\mathcal{F}_\sigma$-absorber of $Y$.

A subset $A$ of a $Q$- or $s$-manifold $(Y,d)$ is called a
{\bf cap set} if $A=\bigcup_{n\in\N}A_n$, where
$A_n\subset A_{n+1}$ are compact $Z$-sets in $Y$,
and, for every compact subset $K\subset Y$, $n\in\N$,
and $\varepsilon>0$, there exist $m>n$ and an embedding
$j:K\to A_m$ satisfying
\[
j|_{K\cap A_n}=\id_{K\cap A_n},\qquad
\sup_{x\in K}d(j(x),x)<\varepsilon.
\]
Trivially, if $Y$ is compact, then it suffices to verify that the above the conditions holds for $K=Y$.

\begin{thm}\label{thm:bgm-cap-characterization}
{\rm(\cite{BGM})}
Let $Y$ be a $Q$- or $s$-manifold, and let $A$ be a
$\sigma$-compact subset of $Y$. Then the following
conditions are equivalent:
\begin{enumerate}
\item[(i)] $Y\setminus A$ is strongly $\mathcal{M}_0$-universal 
in $Y$;
\item[(ii)] $A$ is strongly $\mathcal{M}_0$-universal  in $Y$;
\item[(iii)] $A$ is strongly $\mathcal{F}_\sigma$-universal in $Y$;
\item[(iv)] $A$ is an $\mathcal{F}_\sigma$-absorber of $Y$;
\item[(v)] $A$ is a cap set for $Y$.
\end{enumerate}
Furthermore, if $Y\approx Q$, then they are  also equivalent:
\begin{enumerate}
\item[(vi)]  for each $\varepsilon>0$ and $K\in\mathcal{Z}(Y)$, there 
exists a $Z$-embedding $j:Y\to Y$ such that 
\[j|_K=\id_K,\quad d(j,\id_Y)<\varepsilon,\quad j(Y\setminus K)\subset A;\]
\item[(vii)]  $(Y,A)\approx (Q,B(Q))$.
\end{enumerate}
\end{thm}

We also need a result which transfers strong universality from a
homotopy dense subspace to the ambient space.

\begin{prop}\label{prop:bgm-universality-lifting}
{\rm(\cite{BGM})}
Let $Y$ be an ANR, and let $M\subset Y$ be homotopy dense
in $Y$. Suppose that $A\subset M$ is strongly
$\mathcal{F}_\sigma$-universal in $M$. Then, for every compact metric
space $K$, every closed subset $L\subset K$, every
$\mathcal{F}_\sigma$-set $U\subset K$, and every continuous map
$f:K\to Y$ such that $f|_L$ is a $Z$-embedding, there exists
a $Z$-embedding $g:K\to Y$ arbitrarily close to $f$ satisfying
\[
g|_L=f|_L,\qquad
g(K\setminus L)\subset M,\qquad
g^{-1}(A)\setminus L=U\setminus L.
\]
\end{prop}


For $A\subset B\subset Y$, the pair $(B,A)$ is called {\bf strongly
$(\mathcal{F}_\sigma,\mathcal{F}_\sigma)$-universal in $Y$} if, for every compact
metric space $K$, every closed subset $L\subset K$, every
$\mathcal{F}_\sigma$-sets $U\subset V\subset K$, every continuous map $\varepsilon:Y\to (0,+\infty)$, and every continuous map $f:K\to Y$
such that $f|_L$ is a $Z$-embedding, there exists a $Z$-embedding
$g:K\to Y$  such that
\[
g|_L=f|_L,\quad d(g(x),f(x))<\varepsilon(f(x)),\quad g^{-1}(A)\setminus L=U\setminus L,\quad
g^{-1}(B)\setminus L=V\setminus L.
\]
Similarly, it is called {\bf strongly 
$(\mathcal{M}_0,\mathcal{F}_\sigma)$-universal} if $V$ is compact and $U$ is an $F_\sigma$-set.

Finally, we shall use the following uniqueness result
for two nested sets.

\begin{thm}\label{thm:bgm-nested-uniqueness}
{\rm(\cite{BGM})}
Let $Y$ be a $Q$- or $s$-manifold and let $(Y,B_1,A_1)$ and  $(Y,B_2,A_2)$ be two triples
which satisfy the following conditions:
\begin{enumerate}
\item[(i)] $A_i$ is an $\mathcal{F}_\sigma$-absorber of $Y$;
\item[(ii)] $B_i$ is $\sigma$-compact and strongly universal
for compacta in $Y$;
\item[(iii)] $A_i$ is strongly $\mathcal{F}_\sigma$-universal in $B_i$.
\end{enumerate}
Then 
\[(Y,B_1,A_1)\approx (Y,B_2,A_2).
\]
\end{thm}

It is not hard to verify that $\big(Q\times Q, (Q\times B(Q))\cup(B(Q)\times Q), Q\times B(Q)\bigr)$ satisfies the conditions in the above theorem. Thus, we have the corollary:
\begin{cor} \label{cor-trip}If $Y\approx Q$ and $A_1\subset B_1\subset Y$ satisfies all conditions in Theorem \ref{thm:bgm-nested-uniqueness}, then 
\[(Y,B_1,A_1)\approx \big(Q\times Q, (Q\times B(Q))\cup(B(Q)\times Q), Q\times B(Q)\bigr).\]
\end{cor}

\section{Topology of the space of Archimedean copulas}\label{Archimedean-copulas}

The following uniqueness result for normalized generators is well known; see \cite{Durante-Fernandez-Sanchez-2016}.
\begin{thm}\label{injection} For $\phi _1,\phi _2\in\Phi $, $C_{\phi _1}=C_{\phi _2}$ if and only if $\phi _1=\phi _2$  if and only if $\phi _1^{-1}=\phi _2^{-1}$.
\end{thm}

The following theorem gives a relation between convergence  of a sequence of  Archimedean copulas and convergence of the sequence of their generators.

\begin{thm}\label{thm-topology} For a sequence $(\phi _n)$ in $\Phi $ and $\phi \in\Phi $, the following statements are equivalent:
\begin{enumerate}
		\renewcommand{\labelenumi}{(\roman{enumi})}
		\item[(a)] $(\phi _n)$ pointwise converges to $\phi $ on $]0,1]$,
		\item[(b)] $(\phi _n^{-1})$ pointwise converges to $\phi ^{-1}$ on $[0,+\infty]$,
		\item[(b')] $(\phi _n^{-1})$ uniformly converges to $\phi^{-1} $ on $[0,+\infty]$,
		\item[(c)] $(C_{\phi _n})$ pointwise converges to $C_\phi $ on $\I^2$;
        \item[(c')] $(C_{\phi _n})$ uniformly converges to $C_\phi $ on $\I^2$.

\end{enumerate}
 \end{thm}

\begin{proof}
The implications (c)$\Leftrightarrow$(c')$\Leftrightarrow$(a) were stated in  \cite{Klement-Mesiar-2001}.
It is straightforward to verify the implications (a)$\Leftrightarrow$(b)$\Leftrightarrow$(b').
\end{proof}

\begin{rem} (1) Unlike the equivalence between (b) and (b'), (a) is not equivalent to the following
\begin{enumerate}
		\renewcommand{\labelenumi}{(\roman{enumi})}
		\item[(a')] $(\phi_n)$ uniformly converges to $\phi$ on $]0,1]$.
			\end{enumerate}
Indeed, for each $\phi\in\Phi_s$, since $\Phi\setminus\Phi_s$ is dense in $\Phi$ in the pointwise converging topology, there exists
a sequence $(\phi_n)$ in $\Phi\setminus\Phi_s$
 such that $(\phi_n)$ pointwise converges to $\phi$. However, it is impossible that
$(\phi_n)$ uniformly converges to $\phi$ since $\phi$ is unbounded but $\phi_n$ is bounded for each $n$.

(2) The statement (b') does not imply that $\phi_n(0)\to \phi(0).$ Indeed, define $\phi$ and $(\phi_n)_{n\geq 3}$ as follows:
\begin{gather*}
\phi(u)=2(1-u), \mbox{ and};\\
\phi_n(u)=\left\{
\begin{array}{ll}
3-(n+2)u   & u\in [0,\tfrac{1}{n}],\\
2-2u & u\in [\tfrac{1}{n},1].
\end{array}
\right.
\end{gather*}
Then
\[\|\phi^{-1}_n-\phi^{-1}\|=\phi^{-1}_n(2)-\phi^{-1}(2)=\tfrac{1}{n+2}\to 0.\]
Thus, (b') holds, but $\phi_n(0)=3\not\to 2=\phi(0).$
\end{rem}

\begin{cor}\label{pairwise hom} We have the following pairwise homeomorphisms $(\mathcal{C}_A,\mathcal{C}_{sA})\approx (\Phi,\Phi_s)\approx  (\Psi,\Psi_s)$, where $\Phi$ is the subspace of
$C(]0,1],\R)$ with the topology of pointwise convergence, and $\Psi$ is the subspace of
$C([0,+\infty],\R)$ with the topology of pointwise convergence, or equivalently, the topology of  uniform convergence.
\end{cor}
\begin{proof} We only need to note that $\Phi$ and $\Psi$ with the topology of pointwise convergence are also metrizable. 
\end{proof}

\section{The topological structure of the space of associative copulas}\label{topology-ass-copula}

For $\phi_0,\phi _1\in\Phi$ and $t\in\I$, let
\[
C_t=C_{(1-t)\phi_0+t\phi _1}.
\]
Then, $C_t\in \mathcal{C}_A$ and $C_i=C_{\phi_i}$ for $i=0,1$. Moreover, we have the following lemma:

\begin{lem}\label{lem-G-map} For every $(u,v)\in \I^2$,
\[\min\{C_0(u,v),C_1(u,v)\}\leq C_{t}(u,v)\leq \max\{C_0(u,v),C_1(u,v)\}.\]
Consequently, $\|C-C_t\|\leq \max\{\|C-C_0\|,\|C-C_1\|\}$ for each $t\in\I$ and $C\in \C$.
\end{lem}

\begin{proof}
Trivially, when $u=0$ or $v=0$ or $t=0,1$, the conclusion holds. Now, for a fixed $(u,v)\in\I ^2$ with $uv\not=0$ and $t\in ]0,1[$, let
\[
F_t(x)
=
\phi_t(x)-\phi_t(u)-\phi_t(v).
\]
Since $\phi_t=(1-t)\phi_0+t\phi_1$,
\[
F_t(x)
=
(1-t)F_0(x)+tF_1(x).
\]
Moreover, for $t\in \I $, it is not hard to verify that
\begin{equation}\label{iff}F_t(x)>0 \mbox{ if and only if } x<C_t(u,v)\quad(0<x\le1).\end{equation}

Let
\[
a=\min\{C_0(u,v),C_1(u,v)\},
\qquad
b=\max\{C_0(u,v),C_1(u,v)\}.
\]
First, if $a>0$, for arbitrary $0<x<a$, then $x<C_0(u,v)$ and $ x<C_1(u,v)$. It follows from the ``if'' part in Formula \eqref{iff} that
$F_0(x)>0$ and $F_1(x)>0$. Thus,
\[
F_t(x)
=
(1-t)F_0(x)+tF_1(x)>0.
\]
It follows from the ``only if'' part in Formula \eqref{iff} that
$
C_t(u,v)>x.
$
Thus,
\[C_t(u,v)\geq a\]
 since $0<x<a$ is arbitrary. If $a=0$, this inequality is immediate.

Second, if $b>0$, then, since $b\ge C_0(u,v)$ and $b\ge C_1(u,v)$, by Formula \eqref{iff},
\[
F_0(b)\le 0,\qquad F_1(b)\le 0.
\]
Hence,
\[
F_t(b)
=
(1-t)F_0(b)+tF_1(b)\le 0.
\]
It follows that
\[
C_t(u,v)\le b.
\]
If $b=0$, then for every $x>0$ in $\I$ we have $F_0(x),F_1(x)\le0$,
hence $F_t(x)\le0$ and $C_t(u,v)\le x$ by Formula~\eqref{iff}.
Letting $x\downarrow0$ gives $C_t(u,v)=0$.

Thus,
\[
\min\{C_0(u,v),C_1(u,v)\}
\le C_t(u,v)\le
\max\{C_0(u,v),C_1(u,v)\}.
\]
\end{proof}

\begin{thm}\label{thm-AR-h-dense} Let $\Phi_0$ be a convex dense set in the space of $\Phi\subset C(]0,1],\R)$ with the topology of pointwise convergence. Then
\[\C_{\Phi_0}=\{C_\phi\mid \phi\in\Phi_0\}\]
is homotopy dense in $\C_a$. In particular, the sets $\C_A$, $\C_{sA}$ and  $\C_A\setminus\C_{sA}$ are homotopy dense in $\C_a$.
The sets $\C_{sA}$ and  $\C_A\setminus\C_{sA}$ are homotopy dense in $\C_A$. And $\C_a$, $\C_A$, $\C_{sA}$ and  $\C_A\setminus\C_{sA}$ are ARs.
\end{thm}
\begin{proof} By \cite{Klement-Mesiar-2001}, $\C_A$ is dense in $\C_a$. It follows from
Theorem \ref{thm-topology} that  $\C_{\Phi_0}$ is dense in $\C_a$. 

Now, we show that the metric space $(\C_{\Phi_0},\|\cdot\|)$ has the (cse)-property.
 Let $K$ be a locally finite and countable simplicial complex and let $f: K^{(0)}\rightarrow \C_{\Phi_0}$ be a map from the $0$-skeleton   $K^{(0)}$ of  $K$ to $\C_{\Phi_0}$. We will define a continuous extension $\overline{f}:|K|\rightarrow \C_{\Phi_0}$ such that, for every simplex $\sigma\in K$
\begin{equation}\label{diam} \operatorname{diam}(\overline{f}(\sigma))= \operatorname{diam}f(\sigma^{(0)}).\end{equation}
Indeed, for $v\in K^{(0)}$, let $\widetilde{f}(v)\in\Phi_0$ such that $f(v)=C_{\widetilde{f}(v)}$. For every simplex $\sigma=\langle v_0,v_1,\cdots, v_n\rangle\in K$ and $t=(t_0,t_1,\cdots,t_n)\in\I^{n+1}$ with $\sum_{i=0}^nt_i=1$, let
\[
\overline{f}(\sum_{i=0}^nt_iv_i)=C_{\sum_{i=0}^nt_i\widetilde{f}(v_i)}.
\]
Since $\Phi_0$ is convex, $\sum_{i=0}^nt_i\widetilde{f}(v_i)\in\Phi_0$. Moreover, by Theorem \ref{thm-topology}, $\overline{f}:\sigma\to \C_{\Phi_0}$ is continuous.
It follows that $\overline{f}:|K|\to \C_{\Phi_0}$ is well-defined and continuous.
Moreover, using Lemma \ref{lem-G-map} and the induction, we have that, for $t=(t_0,t_1,\cdots,t_n)\in\I^{n+1}$ with $\sum_{i=0}^nt_i=1$ and $(u,v)\in\I^2$,
\[
\min\{f(v_i)(u,v)\mid 0\leq i\leq n\}\leq \overline{f}(\sum_{i=0}^nt_iv_i)(u,v) \leq \max\{f(v_i)(u,v)\mid 0\leq i\leq n\}.
\]
It implies that  Formula \eqref{diam} holds.

By Theorem \ref{AR-h-dense}, we can obtain that $\C_{\Phi_0}$ is homotopy dense in $\C_a$, and  $\C_a$ and  $\C_{\Phi_0}$ are ARs.

Since $\Phi$, $\Phi_s$ and $\Phi\setminus\Phi_s$ are convex and dense in $\Phi$, the sets $\C_A$, $\C_{sA}$ and  $\C_A\setminus\C_{sA}$ are homotopy dense in $\C_a$.
The sets $\C_{sA}$ and  $\C_A\setminus\C_{sA}$ are homotopy dense in $\C_A$. And $\C_a$, $\C_A$, $\C_{sA}$ and  $\C_A\setminus\C_{sA}$ are ARs.
\end{proof}

\begin{thm}\label{main-thm-1}
The following pairwise homeomorphism holds:
$$(\C_e,\C_a)\approx(\I\times Q,\{0\}\times Q).$$
\end{thm}
\begin{proof}
It is well-known that $\mathcal{C}_a$ is compact. By Theorem \ref{thm-AR-h-dense},  $\mathcal{C}_a$ is an AR.

By Theorem \ref{thm-AR-h-dense},  $\C_{sA}$ and  $\C_A\setminus\C_{sA}$ are two disjoint homotopy dense sets
 in $\C_a$.  Hence, $\mathcal{C}_a$ has the disjoint-cells property. It follows from Theorem \ref{char-Hibert-cube} that $\mathcal{C}_a\approx Q$. Moreover, $\C_e\approx Q$ by \cite{Liu-Yang-2023}, and
$\C_a$ is a $Z$-set in $\C_e$ by Theorem~\ref{Z-set}.
Since $\{0\}\times Q$ is a $Z$-set in $\I\times Q\approx Q$,
the $Z$-Set Unknotting Theorem (Theorem~\ref{Z-set unknotting})
extends a homeomorphism $\C_a\to\{0\}\times Q$ to a homeomorphism
of the ambient Hilbert cubes. Hence
\[(\C_e,\C_a)\approx(\I\times Q,\{0\}\times Q).\]
\end{proof}

In \cite{Liu-Yang-2023}, we have proved that $(\Su,\C,\C_e)\approx(\I\times\I\times Q,\{0\}\times\I\times Q,\{0\}\times\{0\}\times Q)$, where $\Su$ is the family of all subcopulas. 
Thus, we obtain the following conclusion, which  provides a positive answer to   Problem 1 in \cite{Liu-Yang-2023}.

\begin{cor}\label{cor-qute-homeo}
The following quaternary homeomorphism holds:
$$(\Su,\C,\C_e,\C_a)\approx(\I\times\I\times\I\times Q,\{0\}\times\I\times\I\times Q,\{0\}\times\{0\}\times\I\times Q,\{0\}\times\{0\}\times\{0\}\times Q).$$
\end{cor}

\section{The topological structures of spaces of  Archimedean copulas}\label{topology-Ar-copula}

 The following theorem was proved in \cite{Durante-Fernandez-Sanchez-2016}; however, our proof is completely different from that in \cite{Durante-Fernandez-Sanchez-2016}.


\begin{thm}\label{complete} The spaces  $\C_{A}$ and $\C_{sA}$ are topologically complete.
\end{thm}
\begin{proof} By Corollary \ref{pairwise hom}, it suffices to verify that $(\Psi,\|\cdot\|)$ and $(\Psi_s,\|\cdot\|)$ are topologically complete.

As observed in Subsection~\ref{pre-copula}, $\Psi$ is closed in the Banach space $(C([0,+\infty],\R),\|\cdot\|)$. Hence $(\Psi,\|\cdot\|)$ is complete. 
Moreover, note that $V_n=\{\psi\in \Psi\mid \psi(n)>0\}$ is open in $\Psi$. It follows that $\Psi_s=\bigcap_{n\ge2}V_n$ is a $G_\delta$-set in $\Psi$. Thus,  $(\Psi_s,\|\cdot\|)$ is topologically complete. 
\end{proof}

Let us note the two copulas $W,M:\I^2\to\I$ defined in Subsection \ref{pre-copula}.
\begin{lem}\label{lem-samll} For $C\in \C$ and $0\leq a\leq a'<b'\leq b\leq 1$, we have

(1) for $(u,v)\in [a',b']^2$,
\begin{gather*}
\left|a+(b-a)C(\frac{u-a}{b-a},\frac{v-a}{b-a})-\left(a'+(b'-a')C(\frac{u-a'}{b'-a'},\frac{v-a'}{b'-a'})\right)\right|\\
\leq 4\max\{a'-a,b-b'\};
\end{gather*}
(2) for $(u,v)\in [a,b]^2\setminus [a',b']^2$,
\begin{gather*}
\left|M(u,v)-\left(a+(b-a)C(\frac{u-a}{b-a},\frac{v-a}{b-a})\right)\right|\\
\leq \max\{a'-a,b-b'\}.
\end{gather*}
\end{lem}

\begin{proof}
Put $p=a'-a$, $q=b-b'$, $L=\max\{p,q\}$, $A=b-a$ and
$A'=b'-a'$. For every $x\in[a',b']$, the affine function
\[
l(x)=\frac{x-a'}{A'}-\frac{x-a}{A}
\]
on $[a',b']$ has endpoint values $-\tfrac pA$ and $\tfrac qA$. Hence $|l(x)|\le \tfrac LA$.
For $(u,v)\in[a',b']^2$, write
\[
c=C\left(\frac{u-a}{A},\frac{v-a}{A}\right),\qquad
c'=C\left(\frac{u-a'}{A'},\frac{v-a'}{A'}\right).
\]
It follows from Formula \eqref{1-Lipschitz-condition-1} that 
\[|c-c'|\le |\frac{u-a}{A}-\frac{u-a'}{A'}|+|\frac{v-a}{A}-\frac{v-a'}{A'}|=|l(u)|+|l(v)|\le 2\tfrac LA.\]
Since $c\in[0,1]$ and $A-A'=p+q$, we obtain
\[
\begin{aligned}
|a+Ac-(a'+A'c')|
&\le |-p+(p+q)c|+A'|c-c'|\\
&\le L+\frac{2A'L}{A}\le 3L\le 4L.
\end{aligned}
\]
This proves (1).

For (2), the Fr\'echet--Hoeffding bounds imply that, for
$(u,v)\in[a,b]^2$,
\[
\begin{aligned}
0&\le M(u,v)-a-A C\left(\frac{u-a}{A},\frac{v-a}{A}\right)\\
&\le M(u,v)-a-A W\left(\frac{u-a}{A},\frac{v-a}{A}\right)\\
&=\min\{u-a,v-a,b-u,b-v\}.
\end{aligned}
\]
If $(u,v)\notin[a',b']^2$, at least one of the two coordinates
is smaller than $a'$ or larger than $b'$. The last minimum is
therefore at most $L$. This proves (2).
\end{proof}

For each $C\in\C$ and $t\in]0,\frac{1}{2}]$, define
the following ordinal sum, with the copula $W$ inserted on
the upper interval $]1-t,1[$:
\begin{equation}\label{eq:unified-H}
H(C,t)(u,v)=
\begin{cases}
(1-t)C(\frac{u}{1-t},\frac{v}{1-t})
  &0\le u,v\le1-t,\\[2mm]
(1-t)+tW(\frac{u-(1-t)}{t},
  \frac{v-(1-t)}{t})
  &1-t\le u,v\le1,\\[2mm]
\min\{u,v\}&\text{otherwise}.
\end{cases}
\end{equation}
Put $H(C,0)=C$.

\begin{thm}\label{thm-H-map}
The map $H:\C\times[0,\frac{1}{2}]\to\C$ has the
following properties:
\begin{enumerate}[label=(\roman*)]
\item $H(C,t)$ is associative if and only if $C$ is associative;
\item $H(C,0)=C$;
\item $\|H(C,t)-C\|\le3t$;
\item $H$ is continuous;
\item for $t>0$,
\[
\Delta_{H(C,t)}
 =(1-t)\,\Delta_C\cup\{1\}.
\]
In particular, $1-t$ is the largest idempotent of
$H(C,t)$ strictly smaller than $1$, and the restriction
to $[0,1-t]^2$ determines $C$.
\end{enumerate}
\end{thm}
\begin{proof}
The first assertion follows from the ordinal-sum representation
(\cite{Ling-1965}, cf.\ \cite{Sanchez-Quesada-Molina}) and Theorem \ref{non-Ar};
the second is immediate from the definition.

To establish the third assertion, suppose first that
$\max\{u,v\}\le1-t$. By Formula \eqref{1-Lipschitz-condition-1}, 
\[
\begin{aligned}
|H(C,t)(u,v)-C(u,v)|
&\le t
 +\left|C(\tfrac{u}{1-t},\tfrac{v}{1-t})
                 -C(u,v)\right|\\
&\le t
 +u(\tfrac{1}{1-t}-1)+v(\tfrac{1}{1-t}-1)\\
&\le3t.
\end{aligned}
\]
If $\max\{u,v\}\ge1-t$, both $H(C,t)(u,v)$
and $C(u,v)$ lie between $W(u,v)$ and $M(u,v)$.
Consequently,
\[
|H(C,t)(u,v)-C(u,v)|
\le M(u,v)-W(u,v)\le t.
\]
This establishes (iii), including $t=0$.

For each fixed $t$, the dependence on $C$ is Lipschitz,
since, by the definition of $H$, 
\[\|H(C,t)-H(D,t)\|
 \le(1-t)\|C-D\|\leq \|C-D\|.\]
For $t>0$, the continuity in $t$ follows from Lemma \ref{lem-samll} and an easy observation. 
The estimate in (iii) gives the continuity
at $t=0$. Thus $H$ is continuous as a binary function.

Finally, on $[0,1-t]$ the diagonal of $H(C,t)$
is the rescaled diagonal of $C$, whereas on
$[1-t,1]$ the inserted copy of $W$ has no idempotents
other than its endpoints. Hence
$\Delta_{H(C,t)}
=(1-t)\,\Delta_C\cup\{1\}$.
Since $1\in\Delta_C$, the largest idempotent below
$1$ is $1-t$. The formula on $[0,1-t]^2$ then
recovers $C$, proving (v).
\end{proof}

Let $\mathcal{W}$ be the set of all associative copulas $C$
for which there exists $\alpha\in[\frac{1}{2},1)$ such that
the interval $[\alpha,1]$ is a $W$-component; equivalently,
\[
\mathcal{W}=
\left\{C\in\C_a\bigg|
\begin{array}{l}
\text{there is }\alpha\in[\frac{1}{2},1)\text{ such that}\\
C(u,v)=\alpha+(1-\alpha)
 W(\frac{u-\alpha}{1-\alpha},
   \frac{v-\alpha}{1-\alpha})
 \text{ on }[\alpha,1]^2
\end{array}
\right\}.
\]

\begin{lem}\label{lem-change-0}
For $\mathcal{K}\in\mathcal{Z}(\C_a)$ and
$\varepsilon\in]0,\frac{1}{2}[$, there exists an embedding
$j:\C_a\to\C_a$ satisfying
\[
j|_{\mathcal{K}}=\id_{\mathcal{K}},\qquad
j(\C_a\setminus\mathcal{K})\subset\mathcal{W},
\qquad
\|j(C)-C\|<\varepsilon\quad(C\in\C_a).
\]
\end{lem}
\begin{proof}
For $C\in\C_a$ put
\[
d_\mathcal{K}(C)=\dist(C,\mathcal{K})=\min\{\|C-K\|\mid K\in\mathcal{K}\},
\]
with $d_{\varnothing}(C)=1$ if
$\mathcal{K}=\varnothing$. Since copulas take their
values in $\I $, we have $0\le d_{\mathcal{K}}(C)\le1$.
Define
\[
t(C)=\frac{\varepsilon}{4}d_{\mathcal{K}}(C),
\qquad j(C)=H(C,t(C)).
\]
Theorem~\ref{thm-H-map} shows that $j$ is continuous,
that $j|_{\mathcal{K}}=\id_{\mathcal{K}}$, and that
\[
\|j(C)-C\|
 \le\frac{3\varepsilon}{4}d_{\mathcal{K}}(C)<\varepsilon.
\]
If $C\notin\mathcal{K}$, then $t(C)>0$,
so $j(C)\in\mathcal{W}$.

It remains to verify injectivity. If $C,D\in\mathcal{K}$,
then $j(C)=C$ and $j(D)=D$. If $C\in\mathcal{K}$
and $D\notin\mathcal{K}$, then
\[
\dist(j(D),\mathcal{K})
\ge d_{\mathcal{K}}(D)-\|j(D)-D\|
\ge(1-\tfrac{3\varepsilon}{4})d_{\mathcal{K}}(D)>0,
\]
so $j(C)\ne j(D)$. Finally, if
$C,D\notin\mathcal{K}$ and $j(C)=j(D)$,
part (v) of Theorem~\ref{thm-H-map} recovers
$t(C)=t(D)$ from their common image,
and then recovers $C=D$ from its lower component.
Thus $j$ is injective, and compactness of $\C_a$
implies that $j$ is an embedding.
\end{proof}

\begin{lem}\label{lem-W-absorber}
The set $\mathcal{W}$ is an absorber of $\C_a$.
\end{lem}
\begin{proof}
First, we show that $\mathcal{W}\in\mathcal{Z}_\sigma(\C_a)$.
For every $m\ge1$, let
\[
\mathcal{W}_m=
\left\{C\in\mathcal{W}\bigg|
\begin{array}{l}
\text{the upper }W\text{-component may be}\\
\text{chosen with }\alpha\in[\frac{1}{2},1-\frac{1}{2m}]
\end{array}
\right\}.
\]
Then $\mathcal{W}=\bigcup_{m\ge1}\mathcal{W}_m$.
Each $\mathcal{W}_m$ is closed in $\C_a$.
Indeed, if $C_k\to C$ and $C_k\in\mathcal{W}_m$,
choose corresponding $\alpha_k$ in the fixed compact
interval $[\frac{1}{2},1-\frac{1}{2m}]$. Passing to a subsequence, we may assume
$\alpha_k\to\alpha<1$.
By uniform convergence and the Lipschitz property,
the $W$-component identity passes to the limit on
$[\alpha,1]^2$. Thus $C\in\mathcal{W}_m$.

Every $C\in\mathcal{W}_m$, $\Delta_C\ni \alpha$. It follows from Theorem \ref{non-Ar} that
$\mathcal{W}_m\cap\C_A=\varnothing$.
Since $\C_A$ is homotopy dense in $\C_a$ by
Theorem~\ref{thm-AR-h-dense}, each $\mathcal{W}_m$
is a $Z$-set in $\C_a$. Hence
$\mathcal{W}\in\mathcal{Z}_\sigma(\C_a)$.

We now verify absorption. By
Theorems~\ref{main-thm-1} and~\ref{Z-set unknotting},
given $\varepsilon>0$, there exists
$\delta\in]0,\frac{1}{2}[$ such that any homeomorphism
between two $Z$-sets of $\C_a$ which is
$\delta$-close to the identity extends to a
homeomorphism of $\C_a$ which is
$\varepsilon$-close to the identity.

Let $\mathcal{K},\mathcal{L}\in\mathcal{Z}(\C_a)$.
Lemma~\ref{lem-change-0} gives a
$\delta$-close embedding $j:\C_a\to\C_a$ with
$j|_{\mathcal{K}}=\id_{\mathcal{K}}$ and
$j(\C_a\setminus\mathcal{K})\subset\mathcal{W}$.
Since
\[
j(\mathcal{K}\cup\mathcal{L})
\subset\mathcal{K}\cup\mathcal{W},
\]
the compact set $j(\mathcal{K}\cup\mathcal{L})$ is a closed
$Z_\sigma$-set in the topologically complete
space $\C_a$ and hence is a $Z$-set, by
\cite[Lemma 6.2.2]{vanMill-book-1989}.
The $Z$-set unknotting theorem extends
$j|_{\mathcal{K}\cup\mathcal{L}}$ to a homeomorphism
$\overline j:\C_a\to\C_a$ satisfying
\[
\overline j|_{\mathcal{K}}=\id_{\mathcal{K}},\qquad
\overline j(\mathcal{L}\setminus\mathcal{K})
 \subset\mathcal{W},\qquad
\|\overline j-\id_{\C_a}\|<\varepsilon.
\]
The absorption criterion in Subsection~\ref{subsec:relative-absorbing-preliminaries} now shows that $\mathcal{W}$ is an $\mathcal{F}_\sigma$-absorber of $\C_a$.
\end{proof}

\begin{thm}\label{main-thm-2}
The following pairwise homeomorphisms hold:
$$(\C_a, \C_{A})\approx( Q,s),~~(\C_a, \C_{sA})\approx( Q,s).$$
\end{thm}

\begin{proof} By Theorems \ref{complete} and  \ref{thm-AR-h-dense}, $\C_A$ and $\C_{sA}$ are homotopy dense $G_\delta$-sets in $\C_a$. It follows that $\C_a\setminus \C_A$ and  $\C_a\setminus \C_{sA}$ are $Z_\sigma$-sets in $\C_a$. Moreover, $\mathcal{W}\subset\C_a\setminus \C_A
\subset \C_a\setminus \C_{sA}.$ It follows from Lemma \ref{lem-W-absorber} that $\C_a\setminus \C_A$ and $\C_a\setminus \C_{sA}$ are absorbers of $\C_a\approx Q$. Hence, using Theorem \ref{thm:bgm-cap-characterization}, we can obtain
\[(\C_a,\C_a\setminus \C_A)\approx
(\C_a,\C_a\setminus \C_{sA})\approx (Q,B(Q)).\]
It follows that
\[(\C_a, \C_A)\approx
(\C_a, \C_{sA})\approx (Q,s).\]

\end{proof}

\section{The space of non-strict Archimedean copulas is a $Z_\sigma$-space}\label{topology-non-strict-ar-copula}

A separable metrizable space is called a {\bf $Z_\sigma$-space} if it is a $Z_\sigma$-set in itself. We need the following lemma:
\begin{lem}\rm{(\cite[No. 16 in Exercises to \S 1.4]{Banakh-Radual-1996})}\label{lem-dense-Z-set} Let $Y$ be an AR and $X$ be a homotopy dense set in $Y$. For a closed set $A$ in $Y$,
$A\in\mathcal{Z}(Y)$ if and only if $A\cap X\in\mathcal{Z}(X)$.
\end{lem}

The following theorem is stronger than a result in  \cite{Durante-Fernandez-Sanchez-2016}.
\begin{thm}\label{non-complete} The space $\C_A\setminus\C_{sA}$ of non-strict Archimedean copulas
  is a $Z_\sigma$-space. Therefore,  $\C_A\setminus\C_{sA}$
  is not topologically complete.
\end{thm}

\begin{proof} By Corollary \ref{pairwise hom}, $(\C_A,\C_{sA})\approx (\Psi,\Psi_s)$.
Thus, we need only to verify that $(\Psi\setminus \Psi_s,\|\cdot\|)$ is a $Z_\sigma$-space.

 For each $n\geq 3$, let
$$\Psi^n=\{\psi \in\Psi \mid \psi (n)=0\}.$$
Then $\Psi \setminus\Psi _s=\bigcup_{n\geq 3}\Psi ^n.$ Now we show that $\Psi ^n$ is a $Z$-set in $(\Psi ,\|\cdot\|)$ for each $n\geq 3$, which completes the proof.
First, $\Psi ^n$ is closed in   $(\Psi ,\|\cdot\|)$. Indeed, for every $\psi  \in \Psi \setminus \Psi ^n$, we have $\psi  (n)>0$. Then $B_{\|\cdot\|}(\psi  ,\frac{1}{2}\psi  (n))\cap \Psi ^n=\emptyset.$ Second, since $\Psi_s\cap \Psi ^n=\emptyset$, by Theorem \ref{thm-AR-h-dense}, $\Psi ^n$ is a $Z$-set in $(\Psi,\|\cdot\|)$.
It follows from Theorem \ref{thm-AR-h-dense} and Lemma \ref{lem-dense-Z-set} that $\Psi ^n$ is also a $Z$-set in $(\Psi\setminus\Psi_s,\|\cdot\|)$.
\end{proof}

\begin{rem}\label{rem-non-closed} For every $n\ge3$, the set $\mathcal{E}_n=\{C_\phi \mid \phi^{-1} \in \Psi ^n\}$ is closed in $\mathcal{C}_{A}$ but not  in $\mathcal{C}_a$.
\end{rem}
\begin{proof} By Corollary \ref{pairwise hom}, the former has been proved in Proof of Theorem \ref{non-complete}.
To show the latter,  we only need to verify that there exists a sequence in $\mathcal{E}_3$ converging to a copula
in $\mathcal{C}_a\setminus\mathcal{C}_A$, since
$\mathcal{E}_3\subset\mathcal{E}_n$ for $n\ge3$.
Indeed, consider the copulas $C_{L_n^{-1}}$, $n\ge2$,
where $L_n\in\Psi$ is defined as follows:
$$
L_n(x)=\left\{
\begin{array}{ll}
-\frac{n}{4}x+1 & 0\leq x\leq \frac{1}{n},\\
-\frac{n}{4n-4}x+\frac{3n-2}{4n-4} & \frac{1}{n} \leq x\leq \frac{3n-2}{n},\\
0 & x\geq \frac{3n-2}{n}.
\end{array}
\right.
$$
Then
$$
L_n^{-1}(t)=\left\{
\begin{array}{ll}
-\frac{4n-4}{n}t+\frac{3n-2}{n} & 0 \leq t\leq \frac{3}{4},\\
-\frac{4}{n}t+\frac{4}{n} & \frac{3}{4}\leq t\leq 1.
\end{array}
\right.
$$
Here $L_n(1)=1/2$ and $L_n(3)=0$, so $C_{L_n^{-1}}\in\mathcal E_3$.
Indeed, we can give the limit $C$ of the sequence of $(C_{L_n^{-1}})_{n\geq 2}$ in  $\mathcal{C}_a$.
First, for each $n\geq 2$,
$$
C_{L_n^{-1}}(u,v)=\left\{
\begin{array}{ll}
u+v-\frac{3n-2}{4n-4}&0\leq u,v\leq\frac{3}{4}~\mbox{and}~u+v\geq\frac{3n-2}{4n-4},\\
0 & 0\leq u,v\leq\frac{3}{4}~\mbox{and}~u+v\leq\frac{3n-2}{4n-4},\\
u+\frac{1}{n-1} v-\frac{1}{n-1} & 0\leq u\leq\frac{3}{4},~\frac{3}{4}\leq v\leq 1~\mbox{and}~\frac{4n-4}{n}u+\frac{4}{n}v\geq\frac{4}{n},\\
0 &  0\leq u\leq\frac{3}{4},~\frac{3}{4}\leq v\leq 1~\mbox{and}~\frac{4n-4}{n}u+\frac{4}{n}v\leq\frac{4}{n},\\
v+\frac{1}{n-1} u -\frac{1}{n-1} & 0\leq v\leq\frac{3}{4},~\frac{3}{4}\leq u\leq 1~\mbox{and}~\frac{4n-4}{n}v+\frac{4}{n}u\geq\frac{4}{n},\\
0 &  0\leq v\leq\frac{3}{4},~\frac{3}{4}\leq u\leq 1~\mbox{and}~\frac{4n-4}{n}v+\frac{4}{n}u\leq\frac{4}{n},\\
 u+v-1 &\frac{3}{4}\leq u,v\leq 1~\mbox{and}~u+v\geq\frac{7}{4},\\
 \frac{u+v}{n-1}+\frac{3n-10}{4n-4} &\frac{3}{4}\leq u,v\leq 1~\mbox{and}~u+v\leq\frac{7}{4}
\end{array}
\right.
$$
See Figure \ref{Cln.jpg}.
Hence,
$$
C(u,v)=\left\{
\begin{array}{ll}
u+v-\frac{3}{4}&0\leq u,v\leq\frac{3}{4}~\mbox{and}~u+v\geq\frac{3}{4},\\
0 & 0\leq u,v\leq\frac{3}{4}~\mbox{and}~u+v\leq\frac{3}{4},\\
u & 0\leq u\leq\frac{3}{4},~\frac{3}{4}\leq v\leq 1,\\
v & 0\leq v\leq\frac{3}{4},~\frac{3}{4}\leq u\leq 1,\\
 u+v-1 &\frac{3}{4}\leq u,v\leq 1~\mbox{and}~u+v\geq\frac{7}{4},\\
 \frac{3}{4} &\frac{3}{4}\leq u,v\leq 1~\mbox{and}~u+v\leq\frac{7}{4},
\end{array}
\right.
$$
see Figure \ref{C-lim.jpg}, is the pointwise limit of $(C_{L_n^{-1}})_{n\geq 2}$. By Theorem \ref{thm-topology}, the convergence is uniform.  Indeed, $C=C(\{W,W\},\{]0,\frac{3}{4}[, ]\frac{3}{4},1[\}). $ Hence, $C\not\in\mathcal{C}_A$.

\begin{figure}[htbp]
 \centering
\begin{tikzpicture}[>=latex,scale=1.5]

  \fill[gray!10, opacity=0.1] (0,0) -- (4,0) -- (3,0.5) -- (0.5,3)--(0,4)--cycle;
   \fill[gray!25, opacity=0.25] (3,3) -- (3,0.5) -- (4,0) -- (4,3)--cycle;
      \fill[gray!25, opacity=0.25] (3,3) -- (3,4) -- (0,4) -- (0.5,3)--cycle;
           \fill[gray!35, opacity=0.35] (3,3) -- (0.5,3)  -- (3,0.5)--cycle;
  \fill[gray!55, opacity=0.55] (3,3)--(4,3)--(3,4)--cycle;
  \fill[gray!70, opacity=0.7] (4,4)--(4,3)--(3,4)--cycle;
    \draw[->] (0,0) -- (4.5,0) node[right] {$u$};
    \draw[->] (0,0) -- (0,4.5) node[above] {$v$};

    \draw[gray!30, dashed] (0,0) grid (4,4);

    \draw[thick] (0.5,3) -- (3,0.5);
       \draw[thick] (0,4) -- (0.5,3);
              \draw[thick] (3,0.5) -- (4,0);
    \draw[thick] (3,4) -- (4,3);
     \draw[thick] (0.5,3) -- (4,3);
      \draw[thick] (3,0.5) -- (3,4);
         \draw[dashed] (0,3) -- (0.5,3);
          \draw[dashed] (3,0) -- (3,0.5);
          \draw[dashed] (0,0.5)--(3,0.5);
          \draw[dashed] (0.5,0)--(0.5,3);

      \draw[thick]   (0,0) -- (0,4) -- (4,4) -- (4,0) -- cycle;

      \draw[<-,thick](3.2,3.5)--(3.2,4.2) node[above]{$\frac{u+v}{n-1}+\frac{3n-10}{4n-4}$};
      \draw[<-,thick](3.6,3.7)--(4.2,3.7) node[right]{$u+v-1$};

    \node  at (1,1) {{\bf 0}};
   \node  at (2.1,2.3) {$u + v- \frac{3n-2}{4n-4}$};
   \node  at (3.5,2) {$v+\frac{u}{n-1}$};
                    \node  at (3.5,1.6) {$-\frac{1}{n-1}$};
    \node  at (1.5,3.5) {$u+\frac{v}{n-1}-\frac{1}{n-1}$};

  \node [below] at (0,0) {$0$};
  \node [below] at (0.5,0) {$\frac{1}{4(n-1)}$};
    \node [below] at (4,0) {1};
       \node [below] at (3,0) {$\frac{3}{4}$};

    \node [left] at (0,4) {1};
       \node [left] at (0,0.5) {$\frac{1}{4(n-1)}$};
        \node [left] at (0,3) {$\frac{3}{4}$};

\end{tikzpicture}
     \caption{The regions of $C_{L_n^{-1}}(u,v)$, illustrated for $n=3$.}
    \label{Cln.jpg}
\end{figure}
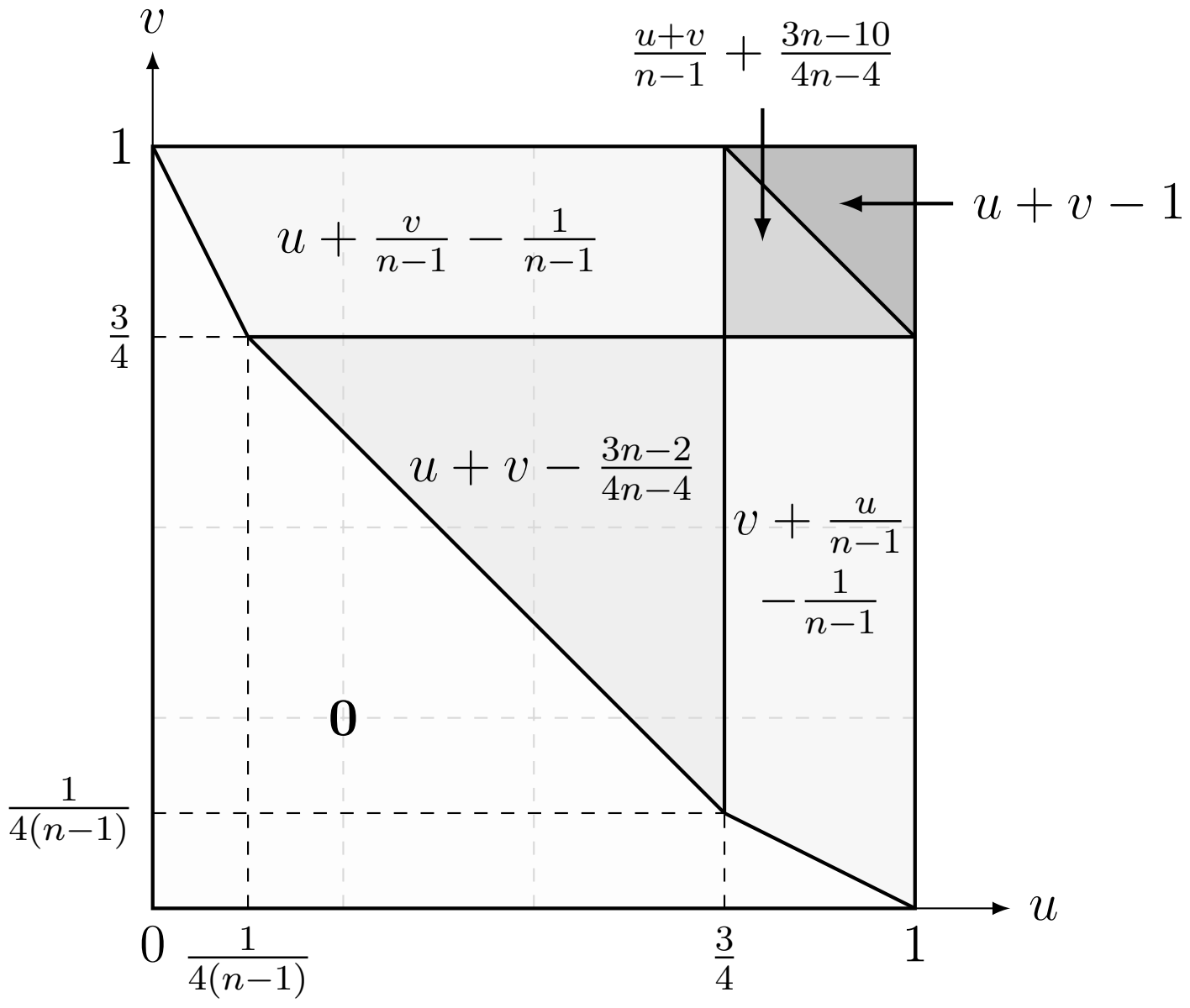

\begin{figure}[htbp]
 \centering
\begin{tikzpicture}[>=latex,scale=1.5]

  \fill[gray!10, opacity=0.1] (0,0) -- (3,0) -- (0,3)--cycle;
  \fill[gray!30, opacity=0.3] (3,3) -- (3,0) -- (0,3)--cycle;
   \fill[gray!20, opacity=0.2] (3,0) -- (4,0) -- (4,3)--(3,3)--cycle;
    \fill[gray!20, opacity=0.2] (0,3) -- (3,3) -- (3,4)--(0,4)--cycle;
   \fill[gray!50, opacity=0.5] (3,3)--(4,3)--(3,4)--cycle;
  \fill[gray!70, opacity=0.7] (4,4)--(4,3)--(3,4)--cycle;

    \draw[->] (0,0) -- (4.5,0) node[right] {$u$};
    \draw[->] (0,0) -- (0,4.5) node[above] {$v$};

    \draw[gray!30, dashed] (0,0) grid (4,4);

    \draw[thick] (0,3) -- (3,0);
    \draw[thick] (3,4) -- (4,3);
     \draw[thick] (0,3) -- (4,3);
      \draw[thick] (3,0) -- (3,4);

      \draw[thick]   (0,0) -- (0,4) -- (4,4) -- (4,0) -- cycle;

    \node  at (1,1) {{\bf 0}};
   \node  at (2,2) {$u + v - \frac{3}{4}$};
   \node  at (3.5,1.5) {$v$};
    \node  at (1.5,3.5) {$u$};
     \node  at (3.3,3.3) {$\frac{3}{4}$};

    \node [below] at (0,0) {$0$};
    \node [below] at (4,0) {1};
       \node [below] at (3,0) {$\frac{3}{4}$};
    \node [left] at (0,4) {1};
        \node [left] at (0,3) {$\frac{3}{4}$};

        \draw[<-,thick](3.6,3.7)--(4.2,3.7) node[right]{$u+v-1$};

\end{tikzpicture}
     \caption{$C(u,v)$}
    \label{C-lim.jpg}
\end{figure}
\end{proof}
For $\alpha\in (\frac{1}{2},1)$, we can generalize $C$ defined in Remark \ref{rem-non-closed} to get an associative copula $C_\alpha$ as follows
$$
C_\alpha(u,v)=\left\{
\begin{array}{ll}
u+v-\alpha&0\leq u,v\leq\alpha~\mbox{and}~u+v\geq\alpha,\\
0 & 0\leq u,v\leq\alpha~\mbox{and}~u+v\leq\alpha,\\
u & 0\leq u\leq\alpha,~\alpha\leq v\leq 1,\\
v & 0\leq v\leq\alpha,~\alpha\leq u\leq 1,\\
 u+v-1 &\alpha\leq u,v\leq 1~\mbox{and}~u+v\geq\alpha+1,\\
 \alpha &\alpha\leq u,v\leq 1~\mbox{and}~u+v\leq\alpha+1
\end{array}
\right.
$$

\section{The topological structure of the finite-generator layers}\label{sec:triple-layers}

We begin with some compact subspaces determined by finite-generators. These spaces will also be used in the proof of the Main Theorem.
For convenience, denote the complementary subspaces by
\[
\mathcal{P}=\C_a\setminus\C_A,\qquad
\mathcal{R}=\C_a\setminus\C_{sA},\qquad
\mathcal{D}=\C_A\setminus\C_{sA}.
\]
For every integer $n\ge 2$, let
\[
\Phi_n=\{\phi\in\Phi\mid\phi(0)\le n\},\quad
\mathcal{E}_n=\{C_\phi\mid\phi\in\Phi_n\},
\quad
\mathcal{F}_n=\cl_{\C_a}\mathcal{E}_n,\quad
\mathcal{F}=\bigcup_{n\ge2}\mathcal{F}_n.
\]
By Corollary~\ref{pairwise hom}, the class of Archimedean copulas
is homeomorphic to the corresponding space of generators.
In particular, by Remark \ref{rem-non-closed}, for every $n\ge2$,
\[
\mathcal{E}_n=\{C_\phi\in \C_A\mid\phi(0)\le n\}
=\{C_\phi\in \C_A\mid\phi^{-1}(n)=0\}
\]
is closed in $\C_A$. Hence
\begin{equation}\label{eq:inter}
\mathcal{F}_n\cap \C_A=\mathcal{E}_n,\qquad \mathcal{F}\cap \C_A=\mathcal{D},\qquad \mathcal{R}=\mathcal{P}\cup \mathcal{F}.
\end{equation}
Since the complement of $s$ in $Q$ is $\PB=Q\setminus s$,
the desired triple homeomorphism on $\C_a$ is equivalent to
\begin{equation}\label{eq:goal}
(\C_a,\mathcal{R},\mathcal{P})\approx
\bigl(Q^2,
(Q\times\PB)\cup(\PB\times Q),Q\times\PB\bigr).
\end{equation}
We shall repeatedly use the generator correspondence in
Corollary~\ref{pairwise hom}, the homotopy density results in
Theorem~\ref{thm-AR-h-dense}, and the estimate for convex
interpolations in Lemma~\ref{lem-G-map}.

\begin{lem}\label{lem:cubes}
 For $n\ge3$, $\mathcal{F}_n\approx Q$ and
$\mathcal{E}_n$ is homotopy dense in $\mathcal{F}_n$. If $m>n\ge2$, then
$\mathcal{F}_n$ is a $Z$-set in $\mathcal{F}_m$, and each $\mathcal{F}_n$ is a
$Z$-set in $\C_a$.
\end{lem}
\begin{proof}
First, note that $\Phi_n$ is a convex set. By Lemma~\ref{lem-G-map},
the convex interpolation of its elements induces extensions of maps
from the vertices of a simplex whose images satisfy the required
diameter estimate. It follows from the argument of
Theorem~\ref{thm-AR-h-dense} that $\mathcal{F}_n$ is a compact AR and that
$\mathcal{E}_n$ is homotopy dense in $\mathcal{F}_n$. 

The subset $A_n$ of $\Phi_n$ consisting of
piecewise affine generators with finitely many rational breakpoints
is convex and dense. Choose $p$ with
$1<p<\log_2 n$ and let $\phi_p(u)=2^p(1-u)^p$.
Then $\phi_p$ is strictly convex and belongs to $\Phi_n$.
It follows that the subset $B_n$ of strictly convex generators is also
convex and dense, since every $\phi\in\Phi_n$ can be approximated
by $(1-t)\phi+t\phi_p\in B_n$ as $t\downarrow0$.
The two subsets $A_n$ and $B_n$ are disjoint. Applying the same extension argument,
we obtain two disjoint homotopy dense subsets of $\mathcal{F}_n$.
Therefore, $\mathcal{F}_n$ has the disjoint-cells property.
Since it is a compact AR, the Hilbert cube characterization
theorem (Theorem \ref{char-Hibert-cube}) yields $\mathcal{F}_n\approx Q$.

Next, let $m>n$. Consider the convex subset
\[
\Phi_m^{>n}=\{\phi\in\Phi_m\mid \phi(0)>n\}.
\]
We verify that $C_{\Phi_m^{>n}}$ is dense in $\mathcal{F}_m$.
Indeed, if $\phi(0)\le n$, choose $h\in(n,m)$ and, for $\delta \in ]0,\tfrac{1}{2}[$,
  put
\[
\phi_\delta(u)=\phi(u)
 +(h-\phi(0))(1-\tfrac{u}{\delta})_+,
\]
where, $a_+=\max\{0,a\}.$ Then $\phi_\delta\in\Phi_m^{>n}$, and the corresponding
copulas converge uniformly to $C_\phi$ as $\delta\downarrow0$.
Because $\Phi_m^{>n}$ is convex, the simplex-wise interpolation
of generators used in the proof of
Theorem~\ref{thm-AR-h-dense}, together with
Lemma~\ref{lem-G-map}, shows that the metric space
$\mathcal{C}_{\Phi_m^{>n}}$ has the (cse)-property.
Since it is dense in $\mathcal{F}_m$, Theorem~\ref{AR-h-dense}
implies that $\mathcal{C}_{\Phi_m^{>n}}$ is homotopy dense
in $\mathcal{F}_m$. Moreover, this image is disjoint from $\mathcal{F}_n$,
because $\mathcal{F}_n\cap \C_A=\mathcal{E}_n$. Since $\mathcal{F}_n$ is closed in $\mathcal{F}_m$,
it follows that $\mathcal{F}_n$ is a $Z$-set in $\mathcal{F}_m$.

Finally, since $\mathcal{F}_n\cap \C_{sA}=\varnothing$ and $\C_{sA}$ is homotopy dense
in $\C_a$ by Theorem~\ref{thm-AR-h-dense},
we conclude that $\mathcal{F}_n\in\mathcal Z(\C_a)$,
as required.
\end{proof}

\begin{lem}\label{lem:upper}
Suppose $\phi\in\Phi_n$, $\phi(0)<n$, and
$\phi'_-(1)<0$. If $\alpha\in ]\tfrac12,1[$ satisfies 
\[
\frac{\phi(0)}{\phi(\tfrac{1}{2\alpha})}<n,
\]
then $H(C_\phi,1-\alpha)\in \mathcal{F}_n\setminus \mathcal{E}_n$,
 $\Delta_{H(C_\phi,1-\alpha)}=\{0,\alpha,1\}$, and
\[
\|H(C_\phi,1-\alpha)-C_\phi\|\le3(1-\alpha),
\]
where $H:\mathcal{C}_a\times\I\to \mathcal{C}_a$ is the map defined in Theorem~\ref{thm-H-map}.
\end{lem}

\begin{proof} Using Theorem~\ref{thm-H-map}, we only verify that $H(C_\phi,1-\alpha)\in \mathcal{F}_n$. By the definition of $H$ in Theorem~\ref{thm-H-map}:
\[\begin{array}{ll}
&H(C_\phi,1-\alpha)(u,v)\\
=&C\big(\{C_\phi,W\},\{]0,\alpha[,]\alpha,1[\}\big)\\
=&
\begin{cases}
\alpha C_\phi(\tfrac{u}{\alpha},\tfrac{v}{\alpha}) &u,v\le\alpha,\\
\alpha+(1-\alpha)W(\tfrac{u-\alpha}{1-\alpha},
 \tfrac{v-\alpha}{1-\alpha}) & u,v\ge\alpha,\\
\min\{u,v\} & \text{otherwise}
\end{cases}\\
=&\begin{cases}
\alpha \phi^{-1}(\phi(\tfrac{u}{\alpha})+\phi(\tfrac{v}{\alpha})) & u,v\le\alpha,\\
\alpha , & u,v\in [\alpha,1] \mbox{ and } u+v-1\le \alpha,\\
u+v-1, & u+v-1\ge \alpha,\\
\min\{u,v\} & \text{otherwise.}
\end{cases}
\end{array}
\]
For $\eta\in ]0,\tfrac12[$, define
\[
a_\eta=\frac{1-2\eta}{\phi(\tfrac{1}{2\alpha})},\qquad
\phi_{\alpha,\eta}(u)=
\begin{cases}
a_\eta\phi(\tfrac{u}{\alpha})+2\eta & 0\le u\le\alpha,\\
\tfrac{2\eta(1-u)}{1-\alpha} & \alpha\le u\le1.
\end{cases}
\]
Since $\phi'_-(1)<0$ and $a_\eta\to \frac{1}{\phi(\frac{1}{2\alpha})}>0$ ($\eta\downarrow 0$),
we may choose $\eta>0$ sufficiently small so that
\[
\frac{a_\eta}{\alpha}\phi'_-(1)
\le -\frac{2\eta}{1-\alpha}.
\]
Thus the left derivative of $\phi_{\alpha,\eta}$ at $\alpha$
does not exceed its right derivative. Thus, $\phi_{\alpha,\eta}$ is
convex and strictly decreasing. Furthermore,
$\phi_{\alpha,\eta}(\tfrac{1}{2})=1$,
$\phi_{\alpha,\eta}(1)=0$, and
$\phi_{\alpha,\eta}(0)<n$ for all sufficiently small $\eta$,
because $\phi_{\alpha,\eta}(0)\to\tfrac{\phi(0)}{\phi(\tfrac{1}{2\alpha})}<n$ ($\eta\downarrow 0$).
Consequently,
$\phi_{\alpha,\eta}\in\Phi_n$ for sufficiently small $\eta>0$.

It is not hard to verify that
\[
\phi_{\alpha,\eta}^{-1}(x)=
\begin{cases}
\alpha\phi^{-1}(\tfrac{x-2\eta}{a_\eta}) & 2\eta\le x\le+\infty,\\
1-\tfrac{(1-\alpha)x}{2\eta} & 0\le x\le 2\eta.
\end{cases}
\]
It follows that, for $(u,v)\in [0,\alpha]^2$,
\[
C_{\phi_{\alpha,\eta}}(u,v)=\alpha \phi^{-1}(\phi(\tfrac{u}{\alpha})+\phi(\tfrac{v}{\alpha})+\tfrac{2\eta}{a_\eta});
\]
 for $(u,v)\in [\alpha,1]^2$, 
\[
C_{\phi_{\alpha,\eta}}(u,v)=
\begin{cases}
\alpha\phi^{-1}\big(\tfrac{2\eta(2-u-v)-2\eta+2\eta\alpha}{(1-\alpha)a_\eta}\big), & u+v-1\le \alpha,\\
u+v-1 &   u+v-1\ge \alpha;
\end{cases}
\]
for $0\le u\le \alpha\le v\le 1$, 
\[
C_{\phi_{\alpha,\eta}}(u,v)=\alpha \phi^{-1}\big(\frac{a_\eta\phi(\tfrac{u}{\alpha})+\tfrac{2\eta(1-v)}{1-\alpha }}{a_\eta}\big);
\]
and for $0\le v\le \alpha\le u\le 1$, 
\[
C_{\phi_{\alpha,\eta}}(u,v)=\alpha \phi^{-1}\big(\frac{a_\eta\phi(\tfrac{v}{\alpha})+\tfrac{2\eta(1-u)}{1-\alpha }}{a_\eta}\big).
\]
Thus, for $(u,v)\in\I^2$, 
\[
C_{\phi_{\alpha,\eta}}(u,v)
 \longrightarrow H(C_\phi,1-\alpha)(u,v)
\qquad(\eta\downarrow0).
\]
By Theorem \ref{thm-topology},
the convergence is uniform. Hence
$H(C_\phi,1-\alpha)\in \mathcal{F}_n$. 
\end{proof}

\begin{prop}\label{prop:layer}
For every $n\ge3$,
\[
(\mathcal{F}_n,\mathcal{F}_n\cap \mathcal{P})\approx(Q,\PB).
\]
In particular, $\mathcal{F}_n\cap \mathcal{P}$ is strongly $\mathcal{F}_\sigma$-universal
in $\mathcal{F}_n$.
\end{prop}
\begin{proof}
By Formula~\eqref{eq:inter}, we have
$\mathcal{F}_n\cap \mathcal{P}=\mathcal{F}_n\setminus \mathcal{E}_n$. 
By Lemma~\ref{lem:cubes}, $\mathcal{E}_n$ is homotopy dense
in $\mathcal{F}_n$. Moreover, by Formula~\eqref{eq:inter}
and Theorem~\ref{complete}, we have
$\mathcal{E}_n=\mathcal{F}_n\cap\C_A$,
which is a $G_\delta$-subset of the compact space
$\mathcal{F}_n$. Consequently,
$\mathcal{F}_n\setminus\mathcal{E}_n$
is an $F_\sigma$-set and thus a countable union of
compact sets. Each such compact set is disjoint from
the homotopy dense set $\mathcal{E}_n$, and hence is
a $Z$-set in $\mathcal{F}_n$. Therefore
$\mathcal{F}_n\setminus\mathcal{E}_n\in\mathcal{Z}_\sigma(\mathcal{F}_n)$.

We first construct relative $Z$-embeddings whose images
lie in $\mathcal{F}_n\setminus\mathcal{E}_n$ outside a prescribed $Z$-set.
Let $\mathcal{K}\in\mathcal Z(\mathcal{F}_n)$ and let
$\varepsilon\in ]0,1[$. Put
\[\delta(f)=\min\{\varepsilon,\|f-\mathcal{K}\|\} \quad\mbox{for }f\in\mathcal{F}_n\setminus\mathcal{K}.\]
(If $\mathcal{K}=\varnothing$, we use
the convention $\|f-\mathcal{K}\|=1$.)
Choose an embedding
$v:\mathcal{F}_n\to\I ^{\mathbb N}$, and denote its
coordinate functions by $v_i$.
Choose an irrational number $r_*\in ]0,\tfrac{1}{2}[$ and let $r_i=\frac{r_*}{i+1}$ for $i=1,2,\cdots$. 
By polygonal interpolation and a locally finite
partition of unity, there exists a continuous map
$h:\mathcal{F}_n\setminus\mathcal{K}\to\Phi_n$ such that 
 every $h(f)$ is piecewise affine with finitely many
rational breakpoints and 
\[\|C_{h(f)}-f\|<\frac{1}{16}\delta(f).\]
Indeed, polygonal interpolation on rational grids containing $\tfrac12$
gives piecewise affine generators in $\Phi_n$.
Choose such generators locally so that their copulas are within
$\tfrac{\delta(f)}{16}$ of $f$ on the corresponding open sets, and combine
them by a locally finite partition of unity. The required estimate
follows from Lemma~\ref{lem-G-map}; local finiteness also gives
the continuity of $h$.

Let $\ell(u)=2(1-u)$. For a fixed $f\in \mathcal{F}_n\setminus\mathcal{K}$, there exist two positive numbers $ \theta(f),\lambda(f)\in ]0,1[$ such that 
$\gamma_f(0)<n$ and $\|C_{\gamma_f}-C_{h(f)}\|<\tfrac{1}{16}\delta(f)$, where $\gamma_f\in C(\I,\R)$ is defined by
\[ 
\gamma_f(u)=(1-\theta(f))h(f)(u)+\theta(f)\ell(u)
+\lambda(f)\left((r_*-u)_+
+\sum_{i\ge1}2^{-i}v_i(f)(r_i-u)_+\right).
\]
And hence, 
\[
\gamma_f\in \Phi_n,\quad 
\gamma'_{f,-}(1)\le-2\theta(f)<0,\quad \|C_{\gamma_f}-f\|<\tfrac{1}{8}\delta(f).
\] 
By a locally finite partition of unity, we can require that $f\mapsto\gamma_f$ is continuous on the metric space $f\in \mathcal{F}_n\setminus\mathcal{K}$.

For a convex function $\kappa:\R\to\R$, write
$J_r(\kappa)=\kappa'_+(r)-\kappa'_-(r)$.
As $h(f)$ and $\ell$ have only rational breakpoints,
we have
\[
J_{r_*}(\gamma_f)=\lambda(f),\qquad
J_{r_i}(\gamma_f)=\lambda(f)2^{-i}v_i(f).
\]
In particular, the ratios of these jumps determine
all coordinates of $v(f)$.

Using Lemma~\ref{lem:upper} and the continuity
of $f\mapsto\gamma_f$, choose a continuous
function $\alpha:\mathcal{F}_n\setminus\mathcal{K}\to]\tfrac{1}{2},1[$,
pointwise sufficiently close to $1$, so that
\[
j(f)=H(C_{\gamma_f},1-\alpha(f))\in\mathcal{F}_n\setminus\mathcal{E}_n,
\qquad
\|j(f)-C_{\gamma_f}\|<\tfrac{1}{8}\delta(f).
\]
Such a continuous choice is possible because
the conditions on $\alpha(f)$ are strict, remain
valid for all $\alpha(f)$ sufficiently close to $1$,
and admit continuous positive minorants on the
metrizable space $\mathcal{F}_n\setminus\mathcal{K}$.
By the triangle inequality,
\[
\|j(f)-f\|<\tfrac{1}{4}\delta(f)
=\tfrac{1}{4}\min\{\varepsilon, \|f-\mathcal{K}\|\}.
\]
Define $j(f)=f$ for $f\in \mathcal{K}$.
The estimate shows that $j$ is continuous
and that $j(\mathcal{F}_n\setminus \mathcal{K})\cap \mathcal{K}=\varnothing$.
Now suppose that $j(f)=j(g)$ for
$f,g\in \mathcal{F}_n\setminus \mathcal{K}$. Then $\Delta_{j(f)}=\Delta_{j(g)}$ and hence 
$\alpha(f)=\alpha(g)$.
The lower Archimedean component then determines
$C_{\gamma_f}=C_{\gamma_g}$.
By uniqueness of the  generator (Theorem \ref{injection}) and the
jump identities above, $v(f)=v(g)$, hence $f=g$.
Therefore, $j$ is an embedding.

To conclude, $j:\mathcal{F}_n\to \mathcal{F}_n$ satisfies all requirements for the pair $(\mathcal{F}_n,\mathcal{F}_n\setminus \mathcal{E}_n)$ in Theorem \ref{thm:bgm-cap-characterization} (vi). It follows 
that
\[(\mathcal{F}_n,\mathcal{F}_n\cap \mathcal{P})=(\mathcal{F}_n,\mathcal{F}_n\setminus \mathcal{E}_n)\approx (Q,B(Q)).\]
\end{proof}

\section{A cap-set structure consisting of finite-generator copulas}\label{sec:triple-relative}

\begin{lem}\label{lem:approx}
If $T$ is a compact metric space and $f:T\to \C_a$ is continuous,
then for each $\varepsilon>0$ there is an integer $m$
and a continuous map $w:T\to \mathcal{E}_m$
such that $\|w-f\|<\varepsilon$.
If $f(T)\subset \mathcal{F}_n$, one may take $m=n$.
\end{lem}
\begin{proof}
By Theorem~\ref{thm-AR-h-dense}, the set
$\mathcal{D}=\bigcup_{m\ge2}\mathcal{E}_m=\C_A\setminus\C_{sA}$ is dense in $\C_a$.
Since $f(T)$ is compact, we can find finitely many
generators $\phi_1,\ldots,\phi_k\in \Phi\setminus\Phi_s$ whose copulas
form an $\varepsilon$-approximation of $f(T)$. That is,
\[\bigcup_{i=1}^kB_{\|\cdot\|}(C_{\phi _i},\varepsilon)\supset f(T).\]
Take a partition of unity $(\lambda_i)_{i=1}^k$
on $T$ subordinate to the  open cover 
\[\{f^{-1}\big(B_{\|\cdot\|}(C_{\phi _i},\varepsilon)\big)\mid i=1,2,\cdots,k\}.\]
Choose $m$ so that $\phi_i(0)\le m$ for every $i$,
and define
\[
\phi_t=\sum_{i=1}^k\lambda_i(t)\phi_i.
\]
The convexity of $\Phi_m$ implies that
$\phi_t\in\Phi_m$. Moreover,
Lemma~\ref{lem-G-map} shows that $C_{\phi_t}$ lies
pointwise between the copulas participating
in the convex combination. Hence, $C_{\phi_t}$ is
$\varepsilon$-close to $f(t)$.  Since the map $t\mapsto\phi_t$ is continuous,
$w(t)=C_{\phi_t}$ satisfies all requirements.

If $f(T)\subset \mathcal{F}_n$, then the approximating
generators can all be chosen from $\Phi_n$,
since $\mathcal{E}_n$ is dense in $\mathcal{F}_n$. Thus, we may
take $m=n$.
\end{proof}

\begin{lem}\label{lem:relmap}
For every $n\ge2$ and $\varepsilon>0$ there exist $m>n$
and  a continuous map $G:\C_a\to \mathcal{F}_m$ such that
\[
G|_{\mathcal{F}_n}=\id_{\mathcal{F}_n},
\qquad \|G-\id_{\C_a}\| <\varepsilon.
\]
\end{lem}
\begin{proof}

By Lemma~\ref{lem:cubes}, $\mathcal{F}_n$ is a compact AR.
Hence there exists a retraction
\(
r:C(\I ^2,\mathbb R)\longrightarrow \mathcal{F}_n.
\)
Define a continuous map $J: \mathcal{F}_n^2\times \I\to \mathcal{F}_n$ as follows
\[
J(f,g,t)=r\bigl((1-t)f+t\,g\bigr).
\]
It follows from the compactness of $\mathcal{F}_n^2\times\I$ that there exists $\delta\in ]0,\frac{\varepsilon}{2}[$ such that  
\begin{equation}\label{equ+1}
\max\big\{\|J(f,g,t)-f\|\mid f,g\in\mathcal{F}_n,\ \|f-g\|\le\delta,\ t\in\I\big\}<\frac{\varepsilon}{2}.
\end{equation}

Using Lemma~\ref{lem:approx}, choose
two continuous maps $v:\mathcal{F}_n\to \mathcal{E}_n$
and $w:\C_a\to \mathcal{E}_m$, where $m>n$, satisfying the conditions that
\begin{equation}\label{equ+2}
\|v(f)-f\|<\delta,\quad  \|w(g)-g\|<\varepsilon\quad \mbox{ for } f\in\mathcal{F}_n,~ g\in\mathcal{C}_a.
\end{equation}
Denote 
\[
v(f)=C_{\phi(f)}, ~w(g)=C_{\phi'(g)}\quad\mbox{ for } f\in \mathcal{F}_n\mbox{ and } g\in\C_a.
\]
By Theorems \ref{injection} and \ref{thm-topology}, the maps $f\mapsto \phi(f)$ and $g\mapsto\phi'(g)$ are well-defined and continuous
from $\mathcal{F}_n$ and $\C_a$ to $\Phi_n$ and $\Phi_m$, respectively.

Choose $0<\rho_1<\rho_2<\rho_3$ so small
that 
\begin{equation}\label{equ+4}
\|r(f)-f\|<\frac{\varepsilon}{2},\quad  \mbox{ whenever }\|f-\mathcal{F}_n\|\le\rho_3\mbox{ for } f\in \C_a.
\end{equation}
Let $\alpha,\beta:[0,\infty)\to\I $
be continuous functions satisfying
\[
\begin{aligned}
&\alpha(t)=0\quad(t\le\rho_1), &&
\alpha(t)=1\quad(t\ge\rho_2),\\
&\beta(t)=0\quad(t\le\rho_2), &&
\beta(t)=1\quad(t\ge\rho_3).
\end{aligned}
\]
For $f\in \C_a$, put $t_f=\|f-\mathcal{F}_n\|$ and define
\[
G(f)=
\begin{cases}
J(r(f),v(r(f)),\alpha(t_f)) & t_f\le\rho_2,\\
C_{(1-\beta(t_f))\phi(r(f))+\beta(t_f)\phi'(f)},
 &\rho_2\le t_f\le\rho_3,\\
w(f) & t_f\ge\rho_3.
\end{cases}
\]
The three expressions agree on the common
boundaries. Thus, $G$ is continuous.
It is not hard to verify that $G(f)\in \mathcal{F}_m$ for $f\in\C_a$ since  $\Phi_m$ is convex.
That is, $G(\C_a)\subset \mathcal{F}_m$.
Moreover, for $f\in \mathcal{F}_n$, we have $t_f=0$
and $G(f)=J(f,v(f),0)=f$.

Finally, we verify the approximation condition. Suppose that $f\in\C_a$. If $t_f\le\rho_2$, using
Formulas \eqref{equ+1}, \eqref{equ+2} and \eqref{equ+4}, we have that 
\[
\begin{aligned}
\|G(f)-f\|
&=\|J(r(f),v(r(f)),\alpha(t_f))-f\|\\
&\le \|J(r(f),v(r(f)),\alpha(t_f))-r(f)\|+\|r(f)-f\|\\
&<\frac{\varepsilon}{2}+\frac{\varepsilon}{2}=\varepsilon.
\end{aligned}
\]
If $\rho_2\le t_f\le\rho_3$, then, by Formulas \eqref{equ+2} and \eqref{equ+4},
\[
\|C_{\phi(r(f))}-f\|=\|v(r(f))-f\|\le \|v(r(f))-r(f)\|+\|r(f)-f\|<\delta+\frac{\varepsilon}{2}<\varepsilon;
\]
and, 
\[
\|C_{\phi'(f)}-f\|=\|w(f)-f\|<\varepsilon.
\]
It follows from Lemma \ref{lem-G-map} that 
\[\|G(f)-f\|=\|C_{(1-\beta(t_f))\phi(r(f))+\beta(t_f)\phi'(f)}-f\|<\varepsilon.
\]
If $t_f\ge\rho_3$, using Formula \eqref{equ+2}, we have that
\[
\|G(f)-f\|=\|w(f)-f\|<\varepsilon.
\]
This completes the proof.
\end{proof}

\begin{prop}\label{prop:cap}We have that 
\[
(\C_a,\mathcal{F})\approx (Q,B(Q)).
\]
\end{prop}

\begin{proof}
By Theorems \ref{thm:bgm-cap-characterization} and \ref{main-thm-1}, we only need to verify that the set $\mathcal{F}=\bigcup_{m=3}^\infty\mathcal{F}_n$ is a cap set in $\C_a$. 
By Lemma \ref{lem:cubes}, $\mathcal{F}$ is a $ Z_\sigma$-set in the space $\C_a\approx Q$. To complete the proof, it remainds to show that, 
for every $n\ge3$ and $\varepsilon>0$ there exist $m>n$
and an embedding $j:\C_a\to \mathcal{F}_m$ such that
\begin{equation}\label{+200}
j|_{\mathcal{F}_n}=\id_{\mathcal{F}_n},
\qquad \|j-\id_{\C_a}\|<\varepsilon.
\end{equation}

By Lemma~\ref{lem:relmap}, there exist $m>n$
and a continuous map $G:\C_a\to \mathcal{F}_m$ such that 
\[
G|_{\mathcal{F}_n}=\id_{\mathcal{F}_n},
\qquad \|G-\id_{\C_a}\|<\frac\varepsilon2.
\]
Since $\mathcal{F}_n$ is a $Z$-set in $\mathcal{F}_m$ and $\mathcal{F}_m\approx Q$, there exists a $Z$-imbedding $j:\C_a\to \mathcal{F}_m$ such that 
\[
j|_{\mathcal{F}_n}=G|_{\mathcal{F}_n},\quad \|j-G\|<\frac\varepsilon2.
\]
It follows Formula \eqref{+200} holds. 
\end{proof}

\section{Strong universality in the relative absorbing system}\label{sec:triple-transfer}

\begin{lem}
\label{lem:compactZ}
Let $ Y\approx Q$ and let $M=\bigcup_{n\ge1}M_n$,
where each $M_n$ is a compact $Z$-set in $ Y$.
If $M$ is homotopy dense in $ Y$, then every
compact subset $K\subset M$ is a $Z$-set
both in $ Y$ and in $M$.
\end{lem}
\begin{proof}
Let $K$ be a compact subset of $M$.
Then, $
K=\bigcup_{n\ge1}(K\cap M_n),
$ and for each $n$, the set $K\cap M_n$ is a
closed subset of the $Z$-set $M_n$, and
hence is a $Z$-set in $ Y$.
Therefore, $K$ is a closed $Z_\sigma$-set
in the completely metrizable ANR $ Y$.
It follows that $K\in\mathcal Z( Y)$.
Since $M$ is homotopy dense in $ Y$,
Lemma~\ref{lem-dense-Z-set} gives
$K=K\cap M\in\mathcal Z(M)$.
\end{proof}

\begin{lem}
\label{lem:transfer}
Let $( Y,d)\approx Q$, $P\subset  Y$ and let $(M_n)$ be an increasing
sequence of compact $Z$-sets whose union
$M=\bigcup_nM_n$ is homotopy dense in $ Y$.
Suppose that:
\begin{enumerate}[label=(\roman*)]
\item $M_n$ is a $Z$-set in $M_m$ whenever $m>n$;
\item $(M_n,M_n\cap \mathcal{P})$ is strongly $\mathcal{F}_\sigma$-universal
for every $n$;
\item for every $n$ and $\delta>0$, there exist $m>n$
and a continuous map $G: Y\to M_m$ that $G|_{M_n}=\id_{M_n}$
and $d(G,\id_{ Y})<\delta$.
\end{enumerate}
Then $M\cap P $ is strongly $\mathcal{F}_\sigma$-universal
in $M$. 
\end{lem}

\begin{proof} It is well-known that a homotopy dense subspace of a metric space $X$ is an A(N)R if and only if so is $X$. See \cite[Corollary 6.6.7]{Sakai-book-2013}.
It follows that $M$ is an AR. 

Let $K$ be a compact metric space, let $L\subset K$ be closed,
let $U\subset K$ be an $F_\sigma$-set, and let $f:K\to M$
be continuous with $f|_L$ a $Z$-embedding. Fix $\varepsilon>0$.
If $L=K$, there is nothing to prove.
By Lemma~\ref{lem:compactZ}, $f(L)$ is a $Z$-set in $ Y$.
Since $ Y\approx Q$, there exists a $Z$-embedding $p_0:K\to Y$ with
$p_0|_L=f|_L$ and $d(p_0,f)<\tfrac\varepsilon2$.
In particular, $p_0(K\setminus L)\cap f(L)=\varnothing$.
Define a continuous function $\eta:K\to[0,\infty)$ as follows: 
\[
\eta(x)=\frac18
\min\{\varepsilon,d(p_0(x),f(L))\}.
\]
If $L=\varnothing$, take $\eta\equiv\tfrac\varepsilon8$. Then $\eta^{-1}(0)=L$.

Take an increasing sequence of nonempty compact subsets $T_i$ of
$K\setminus L$ such that
\[
T_i\subset\operatorname{int}_{K\setminus L}T_{i+1},
\qquad \bigcup_{i\ge1}T_i=K\setminus L,
\]
and put $T_0=\varnothing$. 

We shall construct by induction continuous maps $p_i:K\to Y$
and increasing integers $m_i$ such that
\begin{align*}
&p_i|_L=f|_L,\qquad p_i|_{T_{i-1}}=p_{i-1}|_{T_{i-1}},\\
&p_i(T_i)\subset M_{m_i},\qquad p_i|_{T_i}\text{ is an embedding},\\
&p_i^{-1}(P)\cap T_i=U\cap T_i,\\
&d(p_i(x),p_{i-1}(x))<2^{-i-1}\eta(x)
\quad(x\in K\setminus L).
\end{align*}

Let $m_0=1$. Then $m_0$ and $p_0$ satisfy the induction assumptions for $i=0$.

Assume that $p_{i-1}$ and $m_{i-1}$ have been constructed.
Choose an open neighborhood $V_i$ of $T_i$ in $K$ whose closure
is disjoint from $L$. Put
\[
c_i=2^{-i-1}\min_{x\in\cl  V_i}\eta(x)>0.
\]

By condition (iii), choose $m_i>m_{i-1}$ and a continuous map
$G_i: Y\to M_{m_i}$ such that 
\begin{equation}\label{equ+10}
G_i|_{M_{m_{i-1}}}=\id_{M_{m_{i-1}}},\qquad d(G_i,\id_ Y)<\tfrac{c_i}{2}.
\end{equation}
Let $\zeta_i=G_i\circ p_{i-1}|_{T_i}$. Then, $\zeta_i|_{T_{i-1}}=p_{i-1}|_{T_{i-1}}$, and   $\zeta_i(T_i)$ is contained in
the $Z$-set $M_{m_{i-1}}$ of $M_{m_i}$. Hence
$\zeta_i|_{T_{i-1}}$ is a $Z$-embedding.

By condition (ii) and Theorem~\ref{thm:bgm-cap-characterization},
there exists a $Z$-embedding $q_i:T_i\to M_{m_i}$ satisfying the conditions that 
\[
d(q_i,\zeta_i)<\frac{c_i}{2}, \qquad 
q_i|_{T_{i-1}}=p_{i-1}|_{T_{i-1}},\qquad
q_i^{-1}(P)\setminus T_{i-1}
=(U\cap T_i)\setminus T_{i-1}.
\]
By the induction hypothesis, $q_i^{-1}(P)=U\cap T_i$.
It follows from Formula \eqref{equ+10} that $d(q_i(x),p_{i-1}(x))<c_i$ for $x\in T_i$.
Note that $p_{i-1}|_L=f|_L$ and $T_i\cap L=\emptyset$. Thus,
\[d((q_i\cup f|_L)(x),p_{i-1}(x))<c_i\qquad \mbox{ for }x\in T_i\cup L.\]

Since $ Y$ is an AR, there exists a continuous extension $p_i:K\to  Y$ of $q_i\cup f|_L$
such that $d(p_i,p_{i-1})<c_i\le 2^{-i-1}\eta(x)$. Thus $p_i:K\to
 Y$ satisfies all the induction requirements.

The sequence $(p_i)$ converges uniformly to a continuous map
$g:K\to Y$, and
\[
d(g(x),p_0(x))\le \tfrac12\eta(x),\qquad g|_L=f|_L.
\]
In particular, $\sup_{x\in K}d(g(x),f(x))<\varepsilon$.
Since $p_j|_{T_i}=p_i|_{T_i}$ for $j\ge i$, we obtain
\[
g(K\setminus L)\subset M,\qquad
g^{-1}(P)\setminus L=U\setminus L.
\]
Also $g(L)=f(L)\subset M$, so $g(K)\subset M$.
Any two distinct points of $K\setminus L$ belong to some common
$T_i$, on which $g=p_i$ is injective. The restriction $g|_L$
is injective, and the choice of $\eta$ ensures that
$g(K\setminus L)\cap f(L)=\varnothing$.
Thus $g:K\to M$ is an embedding.
Since $g(K)$ is a compact subset of $M$,
Lemma~\ref{lem:compactZ} shows that it is a $Z$-set in $M$.
This proves the required strong $\mathcal \mathcal{F}_\sigma$-universality
of $M\cap P$ in $M$.
\end{proof}

\begin{cor}\label{cor:FinF}
The subspace $\mathcal{F}\cap \mathcal{P}$ of $\mathcal{F}$ is strongly $\mathcal{F}_\sigma$-universal in $\mathcal{F}$.
\end{cor}
\begin{proof}
By Lemma~\ref{lem:cubes}, the sets $\mathcal{F}_n$
satisfy condition (i) of Lemma~\ref{lem:transfer}.
Condition (ii) follows from
Proposition~\ref{prop:layer},
and condition (iii) follows from
Proposition~\ref{lem:relmap}.
Moreover, Theorem~\ref{thm-AR-h-dense}
implies that $\mathcal{F}$ is homotopy dense in $\C_a$.
The assertion follows by applying
Lemma~\ref{lem:transfer} to $M_n=\mathcal{F}_n$.
\end{proof}

\begin{prop}\label{prop:PinR} The set 
$\C\setminus \C_A$ is strongly $\mathcal{F}_\sigma$-universal in $\mathcal{C}_a\setminus\C_{sA}$.
\end{prop}
\begin{proof}
By Formula~\eqref{eq:inter}, we have
$\mathcal{D}\subset \mathcal{F}\subset \mathcal{R}=\mathcal{C}_a\setminus\C_{sA}$.
Theorem~\ref{thm-AR-h-dense} shows that
$\mathcal{D}$ is homotopy dense in $\C_a$.
Restricting the corresponding homotopy
to $\mathcal{R}$, we conclude that $\mathcal{F}$ is
homotopy dense in $\mathcal{R}$.
Moreover, by Theorem~\ref{main-thm-2},
the space $\mathcal{R}$ is homeomorphic to
$\PB$, and is therefore an ANR.

We apply Proposition~\ref{prop:bgm-universality-lifting}
with $\mathcal{R}$ as the ambient ANR, $\mathcal{F}$
as its homotopy dense subspace,
and $\mathcal{F}\cap \mathcal{P}$ as the strongly
$\mathcal{F}_\sigma$-universal subset supplied
by Corollary~\ref{cor:FinF}.
Given a compact metric space $K$, a closed subset $L\subset K$,
an $F_\sigma$-set $U\subset K$, and a continuous map $f:K\to\mathcal R$
such that $f|_L$ is a $Z$-embedding, the cited proposition provides
an arbitrarily close
relative $Z$-embedding $g:K\to \mathcal{R}$ such that
\[
g|_L=f|_L,\qquad
g(K\setminus L)\subset \mathcal{F},\qquad
g^{-1}(\mathcal{F}\cap \mathcal{P})\setminus L=U\setminus L.
\]
On $K\setminus L$, the condition
$g(x)\in \mathcal{P}$ is equivalent to
$g(x)\in \mathcal{F}\cap \mathcal{P}$.
Consequently,
$g^{-1}(\mathcal{P})\setminus L=U\setminus L$,
as required.
\end{proof}

\section{Proof of the Main Theorem}\label{sec:triple-final}

We are now in a position to prove our main theorem.

\begin{proof}[Proof of the Main Theorem]

Theorem~\ref{main-thm-2} shows that
$\mathcal{P}=\C_a\setminus\C_A$ and $\mathcal{R}=\C_a\setminus\C_{sA}$ are $\mathcal{F}_\sigma$-absorbers
in $\C_a\approx Q$. By Theorem~\ref{thm:bgm-cap-characterization},
both sets are $\sigma$-compact and strongly
universal for compacta in $\C_a$.
Furthermore, Proposition~\ref{prop:PinR}
shows that $\mathcal{P}$ is strongly
$\mathcal{F}_\sigma$-universal in $\mathcal{R}$.
Thus, the triple $(\C_a,\C_a\setminus \C_{sA},\C_a\setminus\C_A)$ satisfies the hypotheses of
Theorem~\ref{thm:bgm-nested-uniqueness}. It follows from Corollary \ref{cor-trip} that 
\[
(\C_a,\C_a\setminus \C_{sA},\C_a\setminus\C_A)\approx \big(Q\times Q, (Q\times B(Q))\cup(B(Q)\times Q), Q\times B(Q)\bigr).
\]
This proves
\[
(\C_a,\C_A,\C_{sA})\approx(Q\times Q,Q\times s,s\times s).
\]

Finally, by Theorem~\ref{main-thm-1}, $\C_e\approx Q$, and by
Theorem~\ref{Z-set}, $\C_a$ is a $Z$-set in $\C_e$.
The set $\{0\}\times Q\times Q$ is a $Z$-set in the Hilbert
cube $[0,1]\times Q\times Q$. Therefore, by the unrestricted
$Z$-set unknotting theorem (Theorem~\ref{Z-set unknotting}),
the homeomorphism $C\mapsto(0,h(C))$ from $\C_a$ onto
$\{0\}\times Q\times Q$ extends to a homeomorphism
\[
\widehat h:\C_e\longrightarrow[0,1]\times Q\times Q.
\]
Its restriction to $\C_a$ is $(0,h)$, so
\[
\widehat h(\C_a)=\{0\}\times Q\times Q,\qquad
\widehat h(\C_A)=\{0\}\times Q\times s,\qquad
\widehat h(\C_{sA})=\{0\}\times s\times s.
\]
This proves the asserted quadruple homeomorphism.
\end{proof}

\section*{Declaration of competing interest}

The authors declare that they have no known competing financial interests or personal relationships that could have
appeared to influence the work reported in this paper.

\section*{Acknowledgement}
The authors would like to express their gratitude to Professor Rui Fang from Shantou University for his  valuable suggestions.

\end{document}